\documentclass[reqno,11pt,graphicx,]{amsart}
\usepackage[colorlinks,linkcolor=blue,anchorcolor=yellow,citecolor=red,urlcolor=green]{hyperref}
\usepackage{amsmath,amscd,amsthm,amsfonts,appendix,tikz}
\usepackage{amssymb,mathrsfs,xcolor,bbm,dsfont,verbatim}
\usetikzlibrary{patterns, patterns.meta, decorations.markings, arrows.meta}
\usepackage[OT2,OT1]{fontenc}
\usepackage{caption}
\usepackage{longtable}
\usepackage[all]{xy}

\numberwithin{equation}{section}
\allowdisplaybreaks[4]
\theoremstyle{plain}

\newcommand{\N}{{\mathbb N}}
\newcommand{\NN}{{\mathcal N}}
\newcommand{\n}{{\mathscr N}}

\newcommand{\Gg}{{\mathbf G}}

\newcommand{\Z}{{\mathbb Z}}
\newcommand{\II}{{\mathbb I}}
\newcommand{\R}{{\mathbb R}}

\newcommand{\PP}{\mathbf{P}}
\newcommand{\p}{\mathscr{P}}
\newcommand{\Q}{{\mathbb Q}}
\newcommand{\QQ}{{\mathcal Q}}

\newcommand{\E}{{\mathcal E}}
\newcommand{\B}{{\mathcal B}}
\newcommand{\F}{{\mathbb F}}

\newcommand{\hh}{{\mathbf H}}
\newcommand{\LLL}{{\mathbf L}}
\newcommand{\BB}{{\mathscr B}}

\newcommand{\one}{{\mathbf 1}}
\newcommand{\two}{{\mathbf 2}}
\newcommand{\three}{{\mathbf 3}}
\newcommand{\A}{{\mathscr A}}

\newcommand{\T}{{\mathscr T}}
\newcommand{\M}{{\mathcal M}}
\newcommand{\tT}{{\mathbf t}}
\newcommand{\iI}{{\mathbf i}}

\allowdisplaybreaks

\newtheorem{theorem}{Theorem}[section]
\newtheorem{proposition}[theorem]{Proposition}
\newtheorem{lemma}[theorem]{Lemma}
\newtheorem{corollary}[theorem]{Corollary}
\newtheorem{remark}[theorem]{Remark}
\newtheorem{definition}[theorem]{Definition}

\begin{document}
	\title{Simon's conjecture holds almost surely for Sturmian Hamiltonians}
	
	\author{Jie CAO}
	\address[J. Cao]{Center for Applied Mathematics, KL-AAGDM, Tianjin University, Tianjin 300072, P. R. China.}
	\email{jcao@tju.edu.cn}
	\author{Yanhui QU}
	\address[Y.H. QU]{Department of Mathematical Science, Tsinghua University, Beijing 100084, P. R. China.}
	\email{yhqu@tsinghua.edu.cn}

	\begin{abstract}
		There exists a set of frequencies $ \tilde\II\subset [0,1]\setminus \Q$ of full Lebesgue measure such that for any $(\alpha,\lambda)\in \tilde \II\times [24,\infty)$, 
		$$
		\dim_H \n_{\alpha,\lambda}<\dim_H\Sigma_{\alpha,\lambda}, 
		$$
		where $\Sigma_{\alpha,\lambda}, \n_{\alpha,\lambda}$ are the spectrum and the density of states measure of the Sturmian Hamiltonian $H_{\alpha,\lambda,\theta}$, respectively. 
	\end{abstract}
	\maketitle{\Large}
	\thispagestyle{empty} 

	\section{Introduction}\label{sec-intro}
	
	The {\it Sturmian Hamiltonian} is a discrete Schr\"odinger operator defined on $\ell^2(\Z)$ with Sturmian potential:
	\begin{equation*}
		(H_{\alpha,\lambda,\theta}\psi)_n:=\psi_{n+1}+\psi_{n-1}+\lambda \chi_{[1-\alpha,1)}(n\alpha+\theta\pmod 1)\psi_n,
	\end{equation*}
	where $\alpha\in [0,1]\setminus \Q$ is the {\it frequency}, $\lambda >0$ is the {\it coupling constant} and $\theta\in [0,1]$ is the {\it phase} (where $\chi_A$ is the indicator function of the set $A$). It is well-known that the spectrum of $H_{\alpha,\lambda,\theta}$ is independent of $\theta$ (see \cite{BIST1989}).
	We denote the spectrum by $\Sigma_{\alpha,\lambda}$.
	
	Another spectral object  is the so-called {\it density of states measure (DOS)} $\NN_{\alpha,\lambda}$ supported on $\Sigma_{\alpha,\lambda}$, which is defined by
	\begin{equation}\label{def-dos}
		\int_{\Sigma_{\alpha,\lambda}} g(E)d \NN_{\alpha,\lambda}(E):=\int_0^1\langle \delta_0,g(H_{\alpha,\lambda,\theta})\delta_0\rangle d\theta, \ \ \ \forall g\in C(\Sigma_{\alpha,\lambda}).
	\end{equation}
	
	In this paper, we solve (in almost sure sense) a conjecture of Simon which compares  the Hausdorff dimensions of the spectrum and the DOS. This paper is a continuation  of our previous work \cite{CQ2025}.
	
	At first we recall some notions and terminologies, see for example \cite{Falconer1997}.
	
	Given a subset $A$ of a metric space $X$, we denote the {\it Hausdorff} and {\it box dimensions} of $A$ by
	$
	\dim_HA$ and $  \dim_B A,
	$
	respectively.
	
	Assume  $\mu$ is a  Borel probability measure supported  on a  metric space $X$.   Fix $x\in X$, we define the {\it  lower} and {\it upper } local dimensions of $\mu$ at $x$ as
	\begin{equation}\label{def-loc-dim}
		\underline{d}_\mu(x):=\liminf_{r\to0}\frac{\log \mu(B(x,r))}{\log r}\ \ \ \text{ and }\ \ \ \overline{d}_\mu(x):=\limsup_{r\to0}\frac{\log \mu(B(x,r))}{\log r}.
	\end{equation}
	If  $\underline{d}_\mu(x)=\overline{d}_\mu(x)$, we say that the {\it local  dimension} of   $\mu$ at $x$ exists and denote it by  $d_\mu(x)$. 
	
	The {\it Hausdorff} and {\it packing dimensions} of $\mu$ are defined as
	\begin{equation}\label{dim-meas}
		\begin{cases}
			\dim_H\mu:=\sup\{s: \underline{d}_\mu(x)\ge s \text{ for  } \mu \text{ a.e. }x\in X\},\\
			\dim_P\mu:=\sup\{s: \overline{d}_\mu(x)\ge s \text{ for  } \mu \text{ a.e. }x\in X\}.
		\end{cases}
	\end{equation}
	
	If there exists a constant $d$ such that $\underline{d}_\mu(x)=d\  (\overline{d}_\mu(x)=d)$ for $\mu$ a.e. $x\in X$, then necessarily $\dim_H\mu=d$ ($\dim_P\mu=d$). In this case we say that  $\mu$ is  {\it  exact lower- (upper-)dimensional}. If there exists a constant $d$ such that ${d}_\mu(x)=d$ for $\mu$ a.e. $x\in X$, then necessarily $\dim_H\mu=\dim_P\mu=d$. In this case we say that  $\mu$ is {\it exact-dimensional} (for more details, see \cite[Chapter 10]{Falconer1997}).

	\subsection{Background and previous results}\
	
	The Sturmian Hamiltonians have been extensively studied since their introduction in 1983 (see \cite{KKT1983} and \cite{OPRSS1983}), we refer to \cite{CQ2025,Da2007,Da2017,DEG2015} for detailed surveys and references concerning on them. Here we mainly focus on our current subjects, i.e. Simon's conjecture.

	
We first recall the background in which this conjecture was proposed. Let $X\subset\R^n$ be a domain with compact boundary $\partial X$, and let $\omega^p_X$
	denote the harmonic measure on $\partial X$ with pole $p\in X$. When $X$ is the complement
	of a non-polar compact set we also use the harmonic measure with pole at infinity,
	$\omega^\infty_X$. For further background on harmonic measure we refer the reader to \cite{GM05}. The strict inequality
	$$
	\dim_H\omega^p_X<\dim_H\partial X
	$$
	is called \emph{dimension drop} for harmonic measure.
	
	In the plane, Jones and Wolff \cite{JW88} proved $\dim_H\omega^p_X\le 1$ for every domain
	$X\subset\R^2$, so dimension drop occurs whenever $\dim_H\partial X>1$. In higher
	dimensions, Bourgain \cite{Bou87} showed that for each $n\ge3$ there is $\varepsilon_n>0$
	with $\dim_H\omega^p_X\le n-\varepsilon_n$ for every domain $X\subset\R^n$. Dimension drop
	also occurs for many self-similar and self-conformal fractal boundaries; early results are
	due to Carleson \cite{Ca85}, Makarov--Volberg \cite{MV86}  and Volberg \cite{Vo93}, and Batakis \cite{Bat96} proved it for a
	class of planar Cantor sets including self-similar examples (see also \cite{BZ15} for a generalization).
	
On the other hand, the inequality $\dim_H\omega^p_X<\dim_H\partial X$ is not true for more
general Cantor set $X$, even after assuming a strict regularity of the construction \cite{Bat96}. Similarly, Alpan and Goncharov \cite{AG14} constructed a Cantor-type set $X$ for which $\omega^\infty_X$ and the associated Hausdorff measure are mutually absolutely continuous, so that $\dim_H\omega^\infty_X=\dim_H\partial X$ and no dimension drop occurs. But these particular sets are very much
not Ahlfors regular (Ahlfors regularity might also force dimension drop, see \cite{Azz20} and a quantitative result \cite{CJT2026}). David, Jeznach and Julia \cite{DJJ23} constructed planar $s$-Ahlfors regular Cantor sets of small fractional dimension whose harmonic measure is comparable to $\mathcal{H}^s|_X$. Recently, Cai, Jeznach and Tolsa \cite{CJT26} showed that for every $0 < s < 1$ there exists a compact $s$-Ahlfors regular Cantor-type set $X$ with no dimension drop.

Let us back to the Sturm Hamiltonian. By \cite{BIST1989}, $\gamma(E)=0$ for all $E\in \Sigma_{\alpha,\lambda}$, where $\gamma(E)$ is the Lyapunov exponent of the cocycle relate to the eigen-equation $H_{\alpha,\lambda,\theta}\psi=E\psi$. By Thouless formula and \cite[Theorem A. 14]{Simon2007}, one conclude that $\NN_{\alpha,\lambda}$ is the equilibrium measure of $\Sigma_{\alpha,\lambda}$ . By \cite[Theorem 4.3.14]{Ransford1995}, $\NN_{\alpha,\lambda}$ is also the harmonic measure on $\Sigma_{\alpha,\lambda}$, relative to $\infty$. At this context, Barry Simon has the following conjecture (see for example \cite[footnote 5]{DGY2016}):

\smallskip

\noindent {\bf Conjecture:} For any $\lambda>0$ and $\alpha\in [0,1]\setminus\Q$,  $\dim_H \NN_{\alpha,\lambda}<\dim_H \Sigma_{\alpha,\lambda}.$

\smallskip

For Fibonacci Hamiltonian (that is, $\alpha=(\sqrt{5}-1)/2$), the conjecture was completed solved in \cite{DGY2016}, see also \cite{DG2012} for earlier partial result. Girand \cite{Girand2014} and Mei \cite{Mei2014} showed that the conjecture holds for frequency $\alpha$ with eventually periodic continued fraction expansion and for $\lambda>0$ small. Qu \cite{Qu2016} showed that the conjecture holds for $\alpha_k:=[k,k,\cdots]$ with $k\ne 2$ and for $\lambda$ large enough. Recently, Cao and Yu \cite{CY2026} showed that the conjecture holds for frequency $\alpha$ with eventually periodic continued fraction expansion and for $\lambda>240$,  which considerably improved \cite{Qu2016}.

	\subsection{Main result}\

	To state the main result of this paper, we recall a related result from \cite{CQ2025}. 
	
	In \cite{CQ2025}, we showed that the fractal dimensions of the spectrum and the DOS are almost surely constants. More precisely, we have 

    \bigskip
	
	\noindent {\bf Theorem A(\cite{CQ2025}):} There exist  a   subset $\hat\II\subset [0,1]\setminus \Q$ of full Lebesgue measure and two functions $d, D:[24,\infty)\to (0,1)$  such that for any $(\alpha,\lambda)\in\hat\II\times [24,\infty)$, 
	\begin{equation*}
		\dim_H \NN_{\alpha,\lambda}=\dim_P \NN_{\alpha,\lambda}=d(\lambda) \ \ \text{ and }\ \ 	\dim_H \Sigma_{\alpha,\lambda}=\dim_B \Sigma_{\alpha,\lambda}=D(\lambda).
	\end{equation*}
	
	Our main result deal with Simon's conjecture:
	
	\begin{theorem}\label{main-Simon-conj}
		Let $d$ and $D$ be the dimension functions in Theorem A, then 
		$$d(\lambda)<D(\lambda)\ \   \text{ for any }\ \ \lambda\in [24,\infty).$$
	\end{theorem}
	
	\begin{remark}
		{\rm 
			(i) Combine with Theorem A, we conclude that for any $(\alpha,\lambda)\in\hat\II\times [24,\infty)$,
			$$ 
			\dim_H \NN_{\alpha,\lambda}<\dim_H \Sigma_{\alpha,\lambda}.
			$$
			Consequently, for any $\lambda\in [24,\infty)$, Simon's conjecture holds almost surely.
			
			(ii)We will see that the theorem follows from a  relativized thermodynamical formalism.
		}
	\end{remark} 
	
	\subsection{Ideas of the proof}\

	
	Let us start with the classical case. Assume $I_1,I_2\subset I=[0,1]$ are two disjoint closed intervals and $f:I_1\sqcup I_2\to I$ is $C^2$, uniformly expanding, i.e. $f'(x)\ge C>1$ and $f|_{I_i}: I_i\to I$ is diffeomorphism for $i=1,2$. Then we obtain a cookie-cutter system. Let $X$ be the related repeller. Then $(X,f)$ become a topological dynamical system. Define the geometric potential $\psi:X\to \R$ as $\psi(x):=-\log f'(x)$, then $\psi$ is a H\"older (indeed Lipschitz) function on $X$. Define the pressure function $P:\R\to \R$ as 
	$P(t):=P(t\psi)$, where $P(t\psi)$ is the topological pressure of $t\psi$. It is well-known that
	$P$ is real analytic, strictly decreasing, convex  on $\R$, with 
	$$
	P(0)=\log2=h_{top}(f); \ \ \ P(\dim_H X)=0;\ \  -\infty< P'(-\infty)\le P'(\infty)<0.
	$$
	If we write $\mu_t$ for the Gibbs measure of $t\psi$, then $P'(t)$ has the following formula:
	\begin{equation}\label{deriva-P}
		P'(t)=\int_X \psi d\mu_t=\psi_\ast(\mu_t).
	\end{equation}
	We remark that, $\mu_t$ is also the unique equilibrium state for $t\psi.$
	
	For $t=0$, the measure $\mu_0$ has metric entropy $\log2$, which is also the topological entropy of $f$.
	We call $\mu_0$  the {\it measure of maximal entropy} (it is just the $(1/2,1/2)$-Bernoulli measure on $X$) and we denote it by $\mu_{\max}$ for tradition.  One further has 
	\begin{equation}\label{young-formula}
		\dim_H\mu_{\max}=\frac{\log 2}{-P'(0)}=\frac{h_{\mu_{\max}}(f)}{-\int_X \psi d\mu_{\max}}.
	\end{equation}
	This is the famous Young's formula.
	Notice that since $P$ is convex, we have 
    $$P'(0)\le -\frac{\log 2}{\dim_H X},$$
    where $-\log 2/\dim_H X$ is the slope of the line passing $(0,\log 2)$ and $(\dim_H X,0)$. Consequently, $\dim_H\mu_{\max}\le \dim_HX$ ( of course, this fact also follows from the definition of the dimension of the measure). If moreover, $\psi$ is not cohomological to a constant, then $P$ is strictly convex. In this case, we get $P'(0)< -\log 2/\dim_H X$, which in turn gives $\dim_H\mu_{\max}< \dim_HX.$ This is a version of Simon's conjecture.

    \medskip

   \begin{tikzpicture}[
    xscale=2.2, yscale=1.3,
    every node/.style={font=\small},
    axis/.style={->, >=stealth, thick},
    curve/.style={thick, blue!70!black, smooth, samples=300},
    tangent/.style={thick, red!70!black, dashed},
    asymptote/.style={thick, green!30!black, dotted}
    ]

    \def\A{1.0}
    \def\B{1.2}
    \def\szero{1.8}
    \def\E{0.5}
    \def\F{1.0}
    \def\Eshift{0.3}   
    \pgfmathsetmacro{\Eeff}{\E-\Eshift}
    \pgfmathsetmacro{\D}{(\A*exp(-\B*\szero) + \Eeff*(1-exp(-\F*\szero)))/\szero}

    \draw[axis] (-1.4,0) -- (4.0,0) node[right] {$t$};
    \draw[axis] (0,-2.2) -- (0,3.2) node[above] {$P(t)$};

    \draw[curve] plot[domain=-0.9:3.2, samples=300]
    (\x, {\A*exp(-\B*\x) - \D*\x + \Eeff*(1-exp(-\F*\x))});

    \draw[asymptote] plot[domain=-1.0:3.6, samples=2]
    (\x, {-\D*\x + \Eeff});

    \fill (0,\A) circle (1.5pt);
    \node[left] at (-0.06,\A) {$P(0)=\log 2$};

    \pgfmathsetmacro{\Pprime}{-\A*\B - \D + \Eeff*\F}
    \pgfmathsetmacro{\smax}{-\A/\Pprime}
    \draw[tangent] (-1.0,{\A + \Pprime*(-1.0)}) -- (1.6,{\A + \Pprime*1.6});
    \fill (\smax,0) circle (1.6pt);
    \node[below] at (\smax,-0.10) {$\dim_H\mu_{\max}$};

    \fill (\szero,0) circle (1.8pt);
    \node[below] at (\szero,-0.10) {$\dim_H X$};

\end{tikzpicture}
	
	Now go back to our problem. In \cite{CQ2025}, we explained that the spectrum $\Sigma_{\alpha,\lambda}$ can be viewed as a  random cookie-cutter repeller and one can naturally define two pressure functions $\underline{P}_{a,\lambda}(t)$ and $\overline{P}_{a,\lambda}(t)$ (since now there is no natural dynamics, the pressure function in general does not exist). The nice thing is that we can define a so-called relativized pressure function $\PP_\lambda: \R^+\to \R$ such that for a.e. $\alpha$, one has $\underline{P}_{a,\lambda}=\overline{P}_{a,\lambda}=\PP_\lambda$. Moreover, the unique zero of  $\PP_\lambda$ is $D(\lambda)$, the almost sure Hausdorff dimension of $\Sigma_{\alpha,\lambda}.$ To prove Simon's conjecture, a reasonable idea is to show that $\PP_\lambda$ has similar regularity as that of the function $P$  and obtain  a similar formula  as \eqref{young-formula} for $d(\lambda)$.  In \cite{CQ2025}, we already had some primitive understanding about $\PP_\lambda$ (see Lemma \ref{regularity-P-lambda-CQ}), but it is far from enough for our present purpose. 
	In this paper we succeed to  upgrade it considerably (see Theorem \ref{regularity-P-lambda}) such that it can be applied to Simon's conjecture.
	
	Let us explain more detail. The first thing is that we interpret $\PP_\lambda(t)$ as the so-called relativized pressure of $t\Psi_\lambda,$ where $\Psi_\lambda$ is the geometric potential on the global symbolic space $\Omega$. With this in mind, one can explore the relativized version of thermodynamical formalism for $t\Psi_\lambda$ analogous with that we described above for $t\psi$. As a consequence, we can show that $\PP_\lambda$ is $C^1$, strictly decreasing and strictly convex on $\R^+$ with 
	\begin{equation}\label{deriva-P-lambda}
		\PP_\lambda'(t)=(\Psi_\lambda)_\ast(\n_{\lambda,t}),
	\end{equation}
	where $\n_{\lambda,t}$ is the Gibbs measure of certain complex-looking potential $\Phi_{\lambda,t}$ on $\Omega$. It is also the unique relativized equilibrium state for $t\Psi_\lambda.$ Moreover, we have 
	\begin{equation}\label{form-d-lambda}
		d(\lambda)=\frac{\gamma}{-\PP_\lambda'(0)}.
	\end{equation}
	Now combine with the strict convexity of $\PP_\lambda$, we conclude the proof the Simon's conjecture, i.e. $d(\lambda)<D(\lambda)$.

\begin{tikzpicture}[thick]
    \draw[-stealth] (-2,0)--(6,0);
    \draw[-stealth] (0,-2)--(0,5);

    \draw[domain=0:5,blue=100] (0,2.5).. controls (0.5,0.7) and (3,-1) .. (5.5,-1.8);

    \draw[blue] (-2,4)--(-0.1,4);
    \draw[black] (0,4) circle(.5ex);
    \node[right] at (0,4) {$\infty$};

    \node[left] at (0,2.5) {$\gamma$};
    \fill[black] (0,2.5) circle(.5ex);
    \draw[red,dotted] (0,2.5)--(0.8,0);
    \node[below] at (0.8,0) {$d(\lambda)$};
    \fill[black] (0.8,0) circle(.5ex);

    \node[above] at (1.95,0) {$D(\lambda)$};
    \fill[black] (1.95,0) circle(.5ex);

    \def\u{0.35}
    \pgfmathsetmacro{\Bx}{(1-\u)^3*0 + 3*(1-\u)^2*\u*0.5 + 3*(1-\u)*\u^2*3 + \u^3*5.5}
    \pgfmathsetmacro{\By}{(1-\u)^3*2.5 + 3*(1-\u)^2*\u*0.7 + 3*(1-\u)*\u^2*(-1) + \u^3*(-1.8)}
    \pgfmathsetmacro{\dBx}{3*(1-\u)^2*(0.5-0) + 6*(1-\u)*\u*(3-0.5) + 3*\u^2*(5.5-3)}
    \pgfmathsetmacro{\dBy}{3*(1-\u)^2*(0.7-2.5) + 6*(1-\u)*\u*(-1-0.7) + 3*\u^2*(-1.8-(-1))}
    \pgfmathsetmacro{\slope}{\dBy/\dBx}
    \draw[orange!80!black,dashed,domain=-0.3:3.4,samples=2]
        plot (\x, {\By + \slope*(\x-\Bx)});

    \draw[green!30!black,dashed,domain=-0.5:5.8,samples=2]
        plot (\x, {-1.8 - 0.32*(\x-5.5)});

    \node[blue,left] at (5.25,-0.5) {$\mathbf{P}_{\lambda}(t)$};
    \draw[blue,->] (4.2,-0.6) -- (3.8,-1);

    \node[below right] at (5.8,0) {$t$};
\end{tikzpicture}
	
	\vskip 1cm
	
	The rest of the paper is organized as follows. Section \ref{sec-preliminary} collects the preliminary material needed in the sequel: the almost-additive thermodynamical formalism for topological Markov shifts, some recalled facts from the theory of continued fractions, the construction of the symbolic spaces $\Omega^{a}$ and $\Omega$ together with their fibers $\Omega_{a}$, and the coding of the spectrum $\Sigma_{\alpha,\lambda}$; it also recalls the results from \cite{CQ2025} that will be used later. In Section \ref{RTF} we develop a relativized thermodynamical formalism and derive its main consequences, including equivalent definitions and regularity properties of $\PP_\lambda$, as well as their relevance to Simon's conjecture. Section \ref{sec-technical-lemma} is devoted to the proofs of the technical lemmas stated in Section \ref{RTF} and used in the preceding analysis.

    \vskip 1cm

    \noindent{\bf AI Use Statement:} The authors declare that no AI tools of any form were used in this research.
	\section{Preliminaries}\label{sec-preliminary}

	\subsection{Almost-additive  thermodynamical formalism for topological Markov shift}\
	
	Almost-additive thermodynamical formalism is used in an essential and thorough way in our paper, so we give a relatively detailed account for it.
	For this part, we essentially follow \cite{IY2012}, with some change of notations. See also \cite{Sarig2009}.
	
	\subsubsection{Basic definitions for topological Markov shift}\
	
	Given a finite or countable set $\mathcal A$ and a matrix $C=(c_{ij})_{\mathcal A\times \mathcal A}$ with $c_{ij}=0$ or $1$ and with no row and column made entirely of zeros. Define
	\begin{equation*}\label{def-Sigma}
		\Sigma:=\{x\in \mathcal A^{\mathbb N}: c_{x_ix_{i+1}}=1,\ \forall i\in\mathbb N\}.
	\end{equation*}
	Endow $\Sigma$ with the metric
	\begin{equation*}\label{metric-Sigma}
		d(x,y):=e^{-N(x,y)},\qquad
		\text{where}\quad N(x,y):=\inf\{i\in\mathbb N:x_i\ne y_i\}.
	\end{equation*}
	It is direct to check that $(\Sigma,d)$ is a Polish space (complete and separable metric space).
	
	For $x\in \Sigma$ and $n\in \N$, we write $x|_n:=x_1\cdots x_n$. More generally, for $n<m$, we write $x[n,m]:=x_n\cdots x_m.$
	Define the set of {\it admissible words of length $n$} as:
	\begin{equation*}\label{Sigma-n}
		\Sigma_n:=\{w=w_1\cdots w_n\in \mathcal A^n: c_{w_i w_{i+1}}=1,\ \forall i=1,\cdots,n-1\}=\{x|_n: x\in \Sigma\}.
	\end{equation*}
	Define the set of {\it all admissible words} as
	\begin{equation*}\label{Sigma-ast}
		\Sigma_\ast:=\bigcup_{n\in \N}\Sigma_n.
	\end{equation*}
	For any word $w\in \Sigma_\ast$, we use $|w|$ to denote the length of $w$. For any $x,y\in \Sigma_\ast\cup \Sigma$, we denote the common prefix of $x$ and $y$ by $x\wedge y.$ For each $w\in \Sigma_n$, define the cylinder as
	\begin{equation*}\label{cylinder}
		[w]:=\{x\in \Sigma: x|_n=w\}.
	\end{equation*}
	It is seen that each cylinder is both open and closed and  the topology induced by the metric $d$ coincides with that generated by all the cylinders.
	
	Now define the shift map $\sigma:\Sigma\to \Sigma$ as
	\begin{equation*}\label{def-left-shift}
		\sigma((x_n)_{n\in \N})=(x_{n+1})_{n\in\N}.
	\end{equation*}
	It is seen that $\sigma$ is continuous, so   $(\Sigma,\sigma)$  become a topological dynamical system.
	We call $(\Sigma,\sigma)$ the {\it topological Markov shift (TMS)} determined by $\mathcal A$ and $C$.
	We call $\mathcal A$ the {\it alphabet} and $C$  the {\it incidence matrix} of this TMS. 
	
	For $u,v\in \Omega_\ast$, if $uv\in \Omega_\ast$, then we write $u\to v.$ The TMS $(\Sigma,\sigma)$ is called {\it topologically mixing}, if for any $i,j\in \mathcal A$, there exists $k(i,j)\in \N$ such that for any $k\ge k(i,j)$, there exist $w\in \Sigma_k$ such that $i\to w\to j.$ The TMS $(\Sigma,\sigma)$ is said to satisfy the {\it big images and preimages (BIP)} property  if there exists a finite set $S\subset \mathcal A$ such that for any $a\in \mathcal A,$ there exists $i,j\in S$ such that $i\to a\to j.$
	
	We remark that if $\mathcal A$ is finite, then $(\Sigma,\sigma)$ is better known as a {\it subshift of finite type (SFT)}. The theory for SFT is quite complete due to the compactness of $\Sigma$. On the other hand, if $\mathcal A$ is countable, the theory for TMS is much less complete. The main difficulty come from the non-compactness of $\Sigma$. In this paper, all the TMS have a countable alphabet. As we will see later, we often need to generalize some well-known fact in SFT case to  the general TMS case.
	
	
	\subsubsection{Almost-additive  thermodynamical formalism on TMS}\
	
	Fix a TMS $(\Sigma,\sigma)$. Assume $\Upsilon=\{\upsilon_n:n\in\N\}\subset C(\Sigma,\R)$. We  call $\Upsilon$ a {\it potential} on $\Sigma.$ 
	We say that $\Upsilon$ is {\it almost sub-additive}, if there exists a constant $C_{aa}^+(\Upsilon)>0$ such that
	\begin{equation*}\label{C-aa-Phi}
		\upsilon_{n+m}(x)\le\upsilon_n(x)+\upsilon_m(\sigma^n(x))+C_{aa}^+(\Upsilon),\ \ \forall x\in\Sigma,\ \forall n,m\in \N.
	\end{equation*}
	We say that $\Upsilon$ is {\it almost super-additive}, if $-\Upsilon:=\{-\upsilon_n: n\in \N\}$ is almost sub-additive. We say that $\Upsilon$ is {\it almost-additive}, if $\Upsilon$ is both almost sub-additive and almost super-additive; or equivalently, there exists a constant $C_{aa}(\Upsilon)>0$ such that
	\begin{equation*}
		|\upsilon_{n+m}(x)-\upsilon_n(x)-\upsilon_m(\sigma^n(x))|\le C_{aa}(\Upsilon),\ \ \forall x\in\Sigma,\ \forall n,m\in \N.
	\end{equation*}
	We say that $\Upsilon$ has {\it bounded variation}, if there exists a constant $C_{bv}(\Upsilon)>0$ such that
	\begin{equation*}\label{def-bd-variation}
		\sup\{|\upsilon_n(x)-\upsilon_n(y)|: x|_n=y|_n\}\le C_{bv}(\Upsilon),\ \ \forall n\in \N.
	\end{equation*}
	
	Denote by $\mathcal{F}(\Sigma)$ the set of  almost-additive potentials with  bounded variation. We introduce a relation on $\mathcal F(\Sigma)$ as follows. Given $\Upsilon,U\in\mathcal F(\Sigma)$, define
	\begin{equation}\label{equivalence-relation}
		\Upsilon\sim U \Leftrightarrow \ \exists C>0 \ \  s.t. \ \  |\upsilon_n(x)-u_n(x)|\le C, \ \forall n\in \N, x\in \Sigma.
	\end{equation}
	From the definition, it is seen that $\sim$ is an equivalence relation on $\mathcal F(\Sigma)$.

	Let $\M(\Sigma)$ be the set of $\sigma$-invariant Borel probability measures on $\Sigma$. We equip it with the weak-star topology. More precisely, if we denote by $C_b(\Sigma)$ the set of bounded continuous functions on $\Sigma$, then  $\M(\Sigma)\subset (C_b(\Sigma))^\ast$. The topology of $\M(\Sigma)$ is induced by that of $(C_b(\Sigma))^\ast$. Since $\Sigma$ is a Polish space, it is well-known that there is a metric $\rho$ on  $\M(\Sigma)$, such that $\rho$ induce the weak-star topology on $\M(\Sigma)$ and $(\M(\Sigma),\rho)$  itself is a Polish space (see for example \cite[Section II.6]{Parthasarathy1967} or \cite[Section 2.1]{VO2016}).  Assume $\mu_n,\mu\in \M(\Sigma)$ and $\mu_n$ converges to $\mu$ in weak-star topology, we use the notation $\mu_n\rightharpoonup \mu.$
	
	Given $\mu\in \mathcal M(\Sigma)$ and an almost sub-additive potential $\Upsilon$.  If  $\upsilon_1^+\in L^1(\mu)$, then by the almost sub-additivity of $\Upsilon,$ the following limit exists and 
	\begin{equation}\label{integral-operator}
		\Upsilon_\ast(\mu):=\lim_{n\to\infty} \frac{1}{n}\int_{\Sigma}\upsilon_n d\mu=\inf_{n\in \N}\frac{1}{n}\int_{\Sigma}\left(\upsilon_n+C_{aa}^+(\Upsilon)\right)d\mu\in \{-\infty\}\cup \R.
	\end{equation}
	If moreover,  $\Upsilon\in \mathcal F(\Sigma)$ and   $\upsilon_1\in L^1(\mu)$, then $\Upsilon_\ast(\mu)\in \R.$
	
	The following variational principle is established in \cite[Theorems 2.1 and 3.1]{IY2012}:
	
	\begin{theorem}\cite{IY2012}\label{variation-IY}
		Assume $(\Sigma,\sigma)$ is a topologically mixing TMS with countable alphabet $\mathcal A$ and  $\Upsilon\in \mathcal F(\Sigma)$.
		Then 
		
		(1) For any $a\in \mathcal A,$ the following limit 
		\begin{equation}\label{pressure}
			\lim\limits_{n\to\infty}\frac{1}{n}\log \sum_{x:\sigma^n (x)=x}\exp(\upsilon_n(x))\chi_{[a]}(x)
		\end{equation}
		exists and is not equal to $-\infty$.
		
		(2) The above limit is independent of $a.$  We denote this limit by $P(\Upsilon)$.
		
		(3)  $P(\Upsilon)\in \R$ whenever $\Upsilon$ satisfies
		\begin{equation}\label{condition-upsilon}
			\sup_{x\in \Sigma}\sum_{y\in \sigma^{-1}({x})}e^{\upsilon_1(y)}<\infty.
		\end{equation}

		(4) If $\sup\upsilon_1<\infty$, then the following variational principle holds:
		\begin{equation*}
			P(\Upsilon)=\sup\left\{h_\mu(\sigma)+\Upsilon_\ast(\mu): \mu\in \mathcal M(\Sigma) \text{ with } \Upsilon_\ast(\mu)\ne -\infty\right\},
		\end{equation*}
		where $h_\mu(\sigma)$ is the metric entropy of $\mu.$
	\end{theorem}
	
	Let us make several remarks.
	
	\begin{remark}\label{IM-remark}
		{\rm
			(i) The condition $\sup\upsilon_1<\infty$ in $(4)$ makes sure that $\upsilon_1^+\in L^1(\mu)$ for any $\mu\in \mathcal M(\Sigma)$, hence $\Upsilon_\ast(\mu)$ can be defined.
			
			(ii) Since $\mathcal A$ is countable, it is possible that $h_\mu(\sigma)=\infty$. To avoid infinity minus infinity, the condition $\Upsilon_\ast(\mu)\ne -\infty$ is presented for the measure $\mu$ in the supremum.
			
			(iii) Condition \eqref{condition-upsilon} implies $\sup\upsilon_1<\infty.$ Indeed, for any $y\in \Sigma$, let $x:=\sigma(y)$, then 
			\begin{equation*}
				e^{\upsilon_1(y)}\le \sum_{y'\in \sigma^{-1}({x})}e^{\upsilon_1(y')}\le \sup_{x\in \Sigma}\sum_{y'\in \sigma^{-1}({x})}e^{\upsilon_1(y')}.
			\end{equation*}
		}
		
	\end{remark}

	\begin{definition}
		{\rm (i) The number $P(\Upsilon)$ is called  the {\it Gurevich pressure} of $\Upsilon$.
			
			(ii) If some measure $\mu\in \mathcal M(\Sigma)$ is such that $\Upsilon_\ast(\mu)\ne -\infty$ and
			\begin{equation*}
				P(\Upsilon)=h_\mu(\sigma)+\Upsilon_\ast(\mu),
			\end{equation*}
			then we call $\mu$  an {\it equilibrium state} for $\Upsilon.$
		}
	\end{definition}
	
	The following definition is crucial for the existence and uniqueness of equilibrium state.

	\begin{definition}\label{Gibbs}
		
		Assume   $\Upsilon\in\mathcal{F}(\Sigma)$. A measure $\mu\in\mathcal M(\Sigma)$ is called a Gibbs measure of $\Upsilon$ if there exist two  constants $C\ge1, P\in \R$ such that for any $n\in \N$ and $x\in \Sigma$,
		\begin{equation*}\label{def-Gibbs}
			\frac{1}{C}\le \frac{\mu([x|_n])}{\exp(-nP+\upsilon_n(x))}\le C.
		\end{equation*}
	\end{definition}
	
	The criterion for  existence and uniqueness of Gibbs measure is  established in \cite[Theorem 4.1]{IY2012}:
	
	\begin{theorem}[{\cite{IY2012}}]\label{IY-exist-Gibbs}
		Assume $(\Sigma,\sigma)$ is a topologically mixing TMS with countable alphabet $\mathcal A$ and has the BIP property. Assume $\Upsilon\in \mathcal F(\Sigma)$  satisfies
		\begin{equation}\label{condi-gibbs}
			\sum_{a\in \mathcal A} \sup\left\{\exp(\upsilon_1(x)):x\in [a]\right\}<\infty,
		\end{equation}
		then there is a unique Gibbs measure $\mu$ of $\Upsilon$ and it is ergodic with $P=P(\Upsilon)$. Moreover, $\mu$ is the unique equilibrium state for $\Upsilon.$
	\end{theorem}
	
	\begin{remark}\label{rem-gibbs}
		{\rm (i)
			Notice that condition \eqref{condi-gibbs} implies condition \eqref{condition-upsilon}. Indeed, for any $x\in \Sigma$, the set $\sigma^{-1}(\{x\})=\{ax: a\in \mathcal A, a\to x_1\}.$ Hence 
			\begin{equation*}
				\sum_{y\in \sigma^{-1}({x})}e^{\upsilon_1(y)}=\sum_{a\in \mathcal A, a\to x_1}e^{\upsilon_1(ax)}\le \sum_{a\in \mathcal A} \sup\left\{\exp(\upsilon_1(x')):x'\in [a]\right\}.
			\end{equation*}
			
            (ii)
			In the original statement of \cite[Theorem 4.1]{IY2012}, the condition $h_\mu(\sigma)<\infty$ was needed to ensure that $\mu$ is the unique equilibrium state. Since  \eqref{condi-gibbs} implies  \eqref{condition-upsilon}, by Theorem \ref{variation-IY}(3), $P(\Upsilon)\in \R$. Then by Remark \ref{IM-remark}(iii) and Theorem \ref{variation-IY}(4), $h_{\mu}(\sigma)<\infty$ holds automatically.

			(iii) Assume that $(\Sigma,\sigma)$ and $\Upsilon\in \mathcal F(\Sigma)$ satisfy the assumptions of Theorem \ref{IY-exist-Gibbs}. We claim that if $U\in \mathcal F(\Sigma)$ and $U\sim\Upsilon,$ then $\Upsilon$ and $U$ admit the same Gibbs measure. The reason is the following. Assume $\mu$ is the Gibbs measure of $\Upsilon.$ On the one hand, from Definitions \ref{Gibbs} and \eqref{equivalence-relation}, it is seen that $\mu$ is also a Gibbs measure of $U$. On the other hand, $U$ also satisfies \eqref{condi-gibbs}. So $U$ admits a unique Gibbs measure. Hence, the unique Gibbs measure of $U$ is just $\mu.$}
	\end{remark}

	\subsection{Recall on the theory of continued fraction}\label{sec-continued-fra}\

	We review briefly the theory of continued fraction. For more details, see \cite{Billingsley1995,EW2011,IK2002}.

	From now on, we write  the set of irrationals in $[0,1]$ as
	\begin{equation*}\label{def-I}
		\II:=[0,1]\setminus \Q.
	\end{equation*}
	
	The  {\it Gauss map} $T: \mathbb I\to \II$ is defined by $T(x):=\{1/x\}$, where $\{x\}$ is the fractional part of $x$.
	Assume $\alpha\in \II$ has the continued fraction expansion
	\begin{equation}\label{cfe}
		\alpha=\dfrac{1}{a_1(\alpha)+ \dfrac{1}{a_2(\alpha)+ \dfrac{1}{\ddots}}}=[a_1(\alpha),a_2(\alpha),\cdots].
	\end{equation}
	It is classical  that $T(\alpha)=[a_2(\alpha),a_3(\alpha),\cdots].$
	
	The {\it Gauss measure} $G$ on $\II$ is defined by
	\begin{equation*}\label{gauss-meas}
		G(A):=\frac{1}{\log 2}\int_{A}\frac{dx}{1+x}.
	\end{equation*}
	It is seen that $G$ and the Lebesgue measure on $\II$ are equivalent, thus they have  the same null sets.
	It is well-known that $G$ is $T$-invariant and ergodic (see for example \cite[Theorem 3.7]{EW2011}).
	
	Later in this paper, we will extensively work on symbolic space, so it is quite useful to present the symbolic representation of the system $(\II,T,G)$.
	
	At first, we recall  the definition  of the {\it  full shift}  over $\N$. It is the TMS with alphabet $\N$ and incidence matrix $C$, where $C$ is the constant $1$ matrix, i.e. $c_{ij}=1$ for all $i,j\in \N.$ We usually write it as $(\N^\N,S)$, where $S$ is the shift map.
	For $a\in \N^\N,$ we often simplify the notations $S(a), S^n(a)$ to $Sa, S^na$.
	It is  trivial to check that $(\N^\N,S)$ is topologically mixing and has BIP property.
	
	Now define a map $\Theta:\II\to \N^\N$ as
	\begin{equation*}\label{def-Theta}
		\Theta(\alpha)=a(\alpha), \ \ \ \text{where }\ \  a(\alpha)=(a_n(\alpha))_{n\in \N},
	\end{equation*}
	and $a_n(\alpha)$ is defined by \eqref{cfe}.
	The following property is standard:
	
	\begin{proposition}
		$\Theta:\II\to \N^\N$ is a topological conjugation between $(\II,T)$ and $(\N^\N,S)$. More precisely, $\Theta$ is a homeomorphism such that for any $\alpha\in \II$, we have
		$$
		\Theta\circ T(\alpha)=S\circ \Theta(\alpha).
		$$
	\end{proposition}
	
	Now we write the image of $G$ under $\Theta$ as
	\begin{equation*}
		\Gg:=\Theta_\ast(G).
	\end{equation*}
	Then $\Gg$ is invariant under $S$ and is also ergodic. We call $\Gg$ the {\it Gauss measure} on $\N^\N$. We summarize the above  consideration in the following commutative diagram:
	$$
	\xymatrix{
		(\II,G)\ar[d]_{\Theta} \ar[r]^{T}  &(\II,G)  \ar[d]^{\Theta}  \\
		(\mathbb{N}^{\mathbb{N}},\Gg) \ar[r]^{S} & (\mathbb{N}^{\mathbb{N}},\Gg)  }$$

	Next we recall the algorithm  of rational approximations of $\alpha\in\II$. Assume $\alpha=[a_1,a_2,\cdots]$.   Define  integer sequences $\{p_n(\alpha)\}_{n\geq-1}$ and $ \{q_n(\alpha)\}_{n\geq-1}$ recursively as
	\begin{eqnarray}\label{def-p-q-n}
		\begin{cases}
			p_{-1}(\alpha)=1,\ p_0(\alpha)=0, & p_{n+1}(\alpha)=a_{n+1}p_n(\alpha)+p_{n-1}(\alpha), \ (n\ge 0);\\
			q_{-1}(\alpha)=0,\ q_0(\alpha)=1, & q_{n+1}(\alpha)=a_{n+1}q_n(\alpha)+q_{n-1}(\alpha), \ (n\ge 0).
		\end{cases}
	\end{eqnarray}
	The fraction $p_n(\alpha)/q_n(\alpha)$ is called  the $n$-th {\it convergent}  of $\alpha$.
	
	Assume $a=\Theta(\alpha)$. Later we always use the following convention:
	\begin{equation*}\label{def-q-n-a}
		p_n(a):= p_n(\alpha);\ \ \ q_n(a):= q_n(\alpha).
	\end{equation*}
	
	\begin{remark}\label{q-n-vec-a}
		{\rm
			By \eqref{def-p-q-n}, it is seen that $p_n(a)$ and $q_n(a)$ only depend on the prefix $a|_n$ of $a$. Thus for any $\vec a\in \N^n$, we define
			\begin{equation*}
				p_k(\vec a):=p_k(a),\ \ q_k(\vec a):=q_k(a), \ \ \  k=-1,\cdots,n,
			\end{equation*}
			where $a\in \N^\N$ is such that $a|_n=\vec a.$
		}
	\end{remark}
	
	The following two properties are well-known:
	\begin{lemma}\label{q-n}
		(1) For any $a\in \N^\N$ and $n,m\in \N$, we have
		\begin{equation*}\label{q-n-m}
			q_n(a)q_m(S^na)\le q_{n+m}(a)\le 2q_n(a)q_m(S^na).
		\end{equation*}
		
		(2) For any $\vec a\in\N^n$, we have $\Gg([\vec a])\sim q_n(\vec a)^{-2}.$
	\end{lemma}
	
	See for example \cite[Lemma 4.1]{Qu2018} for (1) and \cite[Eq. (3.23)]{EW2011} for (2).

	Next, we mention two famous constants related to  continued fraction theory, see for example \cite[Corollary 3.8]{EW2011}. The result is formulated in the system $(\N^\N,S,\Gg)$.
	
	\begin{theorem}[\cite{Khinchin1936,Levy1936}]\label{Levy-Khinchin}
		For $\Gg$-a.e. $a\in \N^\N$, we have
		\begin{equation*}\label{L-K}
			\frac{\log q_n(a)}{n}\to\gamma:=\frac{\pi^2}{12\log2}=1.18\cdots;\ \ \ \left(\prod_{i=1}^{n}a_i\right)^{1/n}\to \kappa:=2.68\cdots.
		\end{equation*}
	\end{theorem}
	
	We have mentioned in the introduction that $\gamma$ is the   Levy's constant. Another constant  $\kappa$ is called  {\it Khinchin's constant}.
	
	We need two more basic facts, we list it at below.
	
	\begin{proposition}\label{CF-basic}

		(1)  For $\Gg$-a.e. $a\in \N^\N$,
		\begin{equation*}
			\lim\limits_{n\to\infty}\frac{\sum_{i=1}^{n}a_{2i}}{n}=+\infty.
		\end{equation*}
		
		(2)  $h_\Gg(S)=2\gamma.$
	\end{proposition}
	
	\begin{proof}
		(1) Notice that $S^2$ is also ergodic with respect to $\Gg$. Now applying the ergodic theorem to $f(a):=a_2$, we conclude that for $\Gg$-a.e. $a$
		\begin{equation*}
			\lim\limits_{n\to\infty}\frac{\sum_{i=1}^{n}a_{2i}}{n}=
			\lim_{n\to\infty}\frac{\sum_{i=0}^{n-1}f(S^{2i}a)}{n}=\int_{\N^\N}f(a)d\Gg(a)=+\infty.
		\end{equation*}
		
		(2) See for example \cite[Section 9.4.2]{VO2016}.
	\end{proof}

	
	\subsection{The symbolic space $\Omega^a$ and the coding of the spectrum $\Sigma_{\alpha,\lambda}$}\
	
	This part is an extraction from \cite{CQ2025}, see \cite{CQ2025} for more detail.
	
	\subsubsection{The symbolic space $\Omega^a$}\
	
	Define two  alphabets of types as
	\begin{equation*}
		\T:=\{\one,\two,\three\} \ \ \ \text{ and }\ \ \ \T_0:=\{\one,\three\}.
	\end{equation*}
	
	For each $n\in\N,$ define an alphabet $\A_n$ as
	\begin{equation}\label{alphabet-n}
		\A_n:=\{(\one,k)_n:k=1,\cdots, n+1\}\cup \{(\two,1)_n\}\cup \{(\three,k)_n:k=1,\cdots, n\}.
	\end{equation}
	Then $\#\A_n=2n+2.$ Assume $e=(\tT,k)_n\in \A_n$, we call $\tT, k,n$ {\it the type, the index, the level} of $e$, respectively. We use the notations:
	\begin{equation}\label{type-index-level}
		\tT_e:=\tT;\ \ \ \iI_e:=k; \ \ \  \ell_e:=n.
	\end{equation}
	
	Given $\tT\in \T$ and $\hat e\in \A_{n}$, we call $\tT\hat e$  {\it admissible}, denote by $\tT\to \hat e,$ if
	\begin{align}\label{admissible-T-A}
		\nonumber	(\tT,\hat e)\in& \{(\one,(\two,1)_n)\}\cup\\
		&\{(\two,(\one,k)_n): 1\le k\le n+1\}\cup \{(\two,(\three,k)_n): 1\le k\le n\}\cup\\
		\nonumber&\{(\three,(\one,k)_n):1\le k\le n\}\cup
		\{(\three,(\three,k)_n):1\le k\le n-1\}.
	\end{align}
	Given $e\in\A_n$ and $\hat e\in \A_m$, we call  $e\hat e$  {\it admissible}, denote by
	\begin{equation}\label{admissible-A-A}
		e\to \hat e,  \ \ \text{ if }\ \ \tT_e\to \hat e.
	\end{equation}
	
	For pair $(\A_n, \A_m),$ define the {\it incidence matrix} $A_{nm}$   as
	\begin{equation*}\label{A_ij}
		A_{nm}= (a_{e \hat e}), \ \ \text{where }\ \ a_{e\hat e}=\begin{cases}
			1,& \text{ if } e\to \hat e,\\
			0,& \text{ otherwise}.
		\end{cases}
	\end{equation*}
	
	Assume $a=a_1a_2a_3\cdots\in \N^\N$, define the {\it symbolic space}  $\Omega^{a}$ as
	\begin{eqnarray*}\label{Omega^alpha}
		\Omega^{a}:=\left\{x=x_0x_1x_2\cdots \in \T_0\times\prod_{n=1}^\infty \A_{a_n}: x_n\to x_{n+1}, n\ge0 \right\}.
	\end{eqnarray*}
	Intuitively, $\Omega^{a}$ consists of all the admissible infinite paths. For any $n\ge0$, define the set of {\it admissible words of order $n$} as
	\begin{equation*}\label{def-Omega^alpha_n}
		\Omega^{a}_{n}:=\left\{x|_{n}=x_0x_1\cdots x_n: x\in \Omega^{a}\right\}\ \ \text{ and }\ \  \Omega^{a}_{\ast}:=\bigcup_{n\ge 0} \Omega^{a}_{n}.
	\end{equation*}
	
	\subsubsection{The coding of $\Sigma_{\alpha,\lambda}$}\
	
	\begin{lemma}\label{coding-covering}
		Fix $a\in \N^\N$ and $\lambda>4.$ Then there exists a family of compact intervals $\{B_w^a(\lambda):w\in \Omega^a_\ast\}$ such that the following hold:
		
		(1) For $w\in \Omega^a_0=\{\one,\three\}$, 
		\begin{equation*}\label{0}
			B_{\one}^a(\lambda):=[\lambda-2,\lambda+2]\ \ \text{ and }\ \  B_{\three}^a(\lambda):=[-2,2].
		\end{equation*}
		
		(2) If $u,v\in \Omega^a_\ast$ and $u\prec v$, then $B^a_v(\lambda)\subset B^a_u(\lambda)$. 
		
		(3) $\B^a_n(\lambda):=\{B^a_w(\lambda): w\in \Omega^a_n\}$ is a disjoint family and 
		\begin{equation*}
			\max\{|B^a_w(\lambda)|:w\in \Omega^{a}_{n}\}\to 0, \ \ (n\to\infty).
		\end{equation*}
		
		(4) $\{\B^a_n(\lambda):n\ge0\}$ form a decreasing family of coverings of the spectrum and 
		\begin{equation*}
			\Sigma_{\alpha,\lambda}=\bigcap_{n\ge0}\bigcup_{w\in \Omega^a_n}B^a_w(\lambda).
		\end{equation*}
	\end{lemma}
	
	Now  we can define a natural map $\pi^a_\lambda:\Omega^{a}\to \Sigma_{a,\lambda}$ as
	\begin{equation*}\label{pi^alpha}
		\pi^a_\lambda(x):=\bigcap_{n\ge 0} B_{x|_{n}}^a(\lambda).
	\end{equation*}
	By Lemma \ref{coding-covering}, it is seen that $\pi^a_\lambda$ is a bijection, thus  $\Omega^{a}$  is a {\it coding} of $\Sigma_{a,\lambda}$.

	\subsection{The global symbolic space $\Omega$ and its fibers $\Omega_a$}\

	\subsubsection{  $\Omega$ and its basic property}\
	
	Define the full  alphabet $\mathscr A$ as
	\begin{equation*}\label{def-A}
		\A:=\bigsqcup_{n\in \N} \A_n,
	\end{equation*}
	where  $\A_n$ is defined by \eqref{alphabet-n}.
	Given  $e,\hat e\in \A$.  Assume $e\in \A_n, {\hat e}\in \A_m$, define $e\to \hat e$ by \eqref{admissible-A-A}. Define an {\it incidence matrix} $A=(a_{e\hat e})$  as
	\begin{equation*}\label{}
		a_{e\hat e}:=
		\begin{cases}
			1, & \mbox{if } e\to\hat e , \\
			0, & \mbox{otherwise}.
		\end{cases}
	\end{equation*}
	Define the {\it global symbolic dynamical system} $(\Omega,\sigma)$ to be the TMS with alphabet $\A$ and incidence matrix $A$.  We also call $\Omega$ the {\it global symbolic space}. 
	
	It is shown in \cite[Proposition 4.1]{CQ2025} that:
	
	\begin{proposition}[\cite{CQ2025}]\label{mixing-BIP}
		$(\Omega,\sigma)$ is topologically mixing and satisfies BIP property.
	\end{proposition}
	
	%
	
	\subsubsection{The fiber $\Omega_a$ of the global symbolic space $\Omega$}\label{sec-fiber-Omega}\
	
	We define a natural projection $\Pi:\Omega\to \N^\N$ as
	\begin{equation*}\label{def-Pi}
		\Pi(x):=(\ell_{x_n})_{n\in \N},
	\end{equation*}
	where $\ell_e$ is the level of $e$, see \eqref{type-index-level}.
	It is ready  to check that $\Pi$ is surjective and
	\begin{equation*}\label{factor}
		\Pi\circ\sigma=S\circ\Pi.
	\end{equation*}
	Thus $(\N^\N,S)$ is a factor of $(\Omega,\sigma).$
	
	For any $a\in \N^\N$, define the {\it  fiber of $\Omega$ indexed by $a$} as
	\begin{equation*}
		\Omega_a:=\Pi^{-1}(\{a\})=\{x\in \Omega:\Pi(x)=a\}.
	\end{equation*}
	Assume $a=a_1a_2\cdots\in\N^\N$, then $\Omega_a$ can be expressed as the following equivalent form:
	\begin{equation*}
		\Omega_a=\{x\in \prod_{n\in \N}\A_{a_n}:x_n\to x_{n+1}, n\in \N\}.
	\end{equation*}
	
	For any $\vec a=a_1\cdots a_n\in \N^n$, define
	\begin{equation*}
		\Omega_{\vec a,n}:=\{w\in \prod_{j=1}^n\A_{a_j}:w_j\to w_{j+1},1\le j<n\}.
	\end{equation*}
	For any $a\in \N^\N$, define
	\begin{equation}\label{def-Omega_a,n}
		\Omega_{a,n}:=\Omega_{a|_n, n} \ \ \text{ and }\ \  \Omega_{a,\ast}:=\bigcup_{n\in \N} \Omega_{a,n}.
	\end{equation}
	For each $w\in \Omega_{a,n}$, define the cylinder   $[w]_a$ as
	\begin{equation*}
		[w]_a:=\{x\in \Omega_a: x|_n=w\}.
	\end{equation*}
	
	The following estimate is useful later (see \cite[Lemma 4.3]{CQ2025}).
	
	\begin{lemma}[\cite{CQ2025}]\label{number-Omega-a-n}
		For any $a\in\N^\N$ and $n\in\N$, we have
		\begin{equation*}
			q_{n}(a)\leq\#\Omega_{a,n}\leq10q_{n}(a).
		\end{equation*}
	\end{lemma}

	\subsubsection{Relation between $\Omega_a$ and $\Omega^{a}$}\
	
	For any $a\in \N^\N$, write 
	\begin{equation*}
		\check a:=1a.
	\end{equation*}
	
	In \cite{CQ2025}, we observe that there exists a natural bijection between $\Omega_a$ and $\Omega^{\check a}$. This observation is crucial for us to transfer the spectral problem to a dynamical problem. Now we describe such a bijection.

	%
	
	Define a map $\iota:\Omega\to \{\one,\three\}\times \A_1\times\A^\N$ as
	\begin{equation*}\label{Def-iota}
		\iota(x):=
		\begin{cases}
			\one(\two,1)_1 x, & \mbox{if } \mathbf t_{x_1}=\one  \text{ or } \three,\\
			\three(\one,1)_1 x, & \mbox{if } \mathbf t_{x_1}=\two.
		\end{cases}
	\end{equation*}
	
	It is shown in \cite[Lemma 4.2]{CQ2025} that 
	
	\begin{lemma}[\cite{CQ2025}]\label{iota-a}
		$\iota:\Omega_a\to \Omega^{\check a}$ is a bijection  for any $a\in \N^\N$.
	\end{lemma}
	
	%

For later use, we extend the definition of $\iota$ to $\Omega_\ast$ as follows. For any $w\in \Omega_\ast$, define
\begin{equation}\label{Def-iota-w}
	\iota(w):=
	\begin{cases}
		\one(\two,1)_1 w, & \mbox{if } \mathbf t_{w_1}=\one  \text{ or } \three,\\
		\three(\one,1)_1 w, & \mbox{if } \mathbf t_{w_1}=\two.
	\end{cases}
\end{equation}
As a direct consequence of Lemma \ref{iota-a}, we conclude that 
\begin{equation}\label{iota-Omega-a-n}
	\iota(\Omega_{a,n})=\Omega^{\check a}_{n+1} \ \ \text{ for any }\ \ a\in \N^\N, n\in \N.
\end{equation}

%

\subsubsection{Various subsets of admissible words}\

Later we will encounter various subsets of admissible words.  Now we introduce them.

Given $\tT,\tT'\in \T$ and $\vec{a}=a_1\cdots a_n\in\N^n$, define
\begin{equation}\label{def-Xi-N}
	\begin{cases}
		\ \ \ \Omega_{\vec a,n}(\tT):=\{w\in \Omega_{\vec a,n}: \tT_{w}=\tT\},\\
		\ \ \  \Xi(\tT,\vec a):=\{w_1\cdots w_n\in \prod_{j=1}^n\A_{a_j}: \tT\to w_1; w_j\to w_{j+1},1\le j<n\}, \\
		\Xi(\tT,\vec a,\tT'):=\{w\in \Xi(\tT,\vec a): \tT_{w}=\tT'\}.
	\end{cases}
\end{equation}

From the definition and the admissible rules \eqref{admissible-T-A} and \eqref{admissible-A-A}, it is seen that
\begin{equation}\label{subset-Xi-Omega-n}
	\Omega_{\vec a,n}=\bigsqcup_{\tT\in \T}\Omega_{\vec a,n}(\tT)=\Xi(\one,\vec a)\sqcup \Xi(\two,\vec a) \ \ \text{ and } \ \   \Xi(\three,\vec a)\subset \Xi(\two,\vec a).
\end{equation}

\subsection{Recall from \cite{CQ2025}}\

\subsubsection{Definition of the relativized pressure function $\PP_\lambda$}\

For any $a\in \N^\N, \lambda\in [24,\infty),t\in \R, n\in \N$, define
\begin{equation}\label{def-Q}
	\QQ(a,\lambda,t,n):=\log\sum_{w\in \Omega_{n}^a}|B^{a}_{w}(\lambda)|^t.
\end{equation}

It is shown in \cite[Lemma 3.4]{CQ2025} that 

\begin{lemma}[\cite{CQ2025}]\label{sub-additive}
	Assume $(\lambda,t)\in [24,\infty)\times\R^+$. Then $\QQ^+(\cdot,\lambda,t,1)\in L^1(\Gg)$, and the family of functions $\{\QQ(\cdot,\lambda,t,n): n\in \N\}$ are almost sub-additive on $(\mathbb{N}^{\mathbb{N}},S)$. 
\end{lemma}

Hence  for any $(\lambda,t)\in [24,\infty)\times\R^+$, the following limit exists:
\begin{equation}\label{P-lambda}
	\PP_{\lambda}(t):=\lim_{n\to\infty}\frac{1}{n}\int_{\N^\N} \QQ(a,\lambda,t,n) d\Gg(a).
\end{equation}

The function $\PP_{\lambda}(t)$  is called the {\it relativized pressure function} in \cite{CQ2025}.
The following regularity of $\PP_\lambda(t)$ has been established in  \cite[Proposition 3.6]{CQ2025}.

\begin{lemma}[\cite{CQ2025}]\label{regularity-P-lambda-CQ}
	The function $\PP_\lambda: \R^+\to \R$ is convex, strictly decreasing and continuous on $(0,\infty).$ Moreover, $\PP_\lambda(0)=\gamma$ and $\PP_\lambda(D(\lambda))=0$.
	
	\end{lemma}

	\subsubsection{Definition and basic properties of the geometric potential $\Psi_\lambda$ }\
	
	Fix $\lambda\in [24,\infty)$. Define the {\it geometric potential} $\Psi_\lambda$ on $\Omega$ as
	\begin{equation}\label{def-Psi-lambda}
		\psi_{\lambda,n}(x):=\log|B^{\check a}_{\iota(x)|_{n+1}}(\lambda)|,\ \text{ where }\ a=\Pi(x);\ \  \Psi_\lambda:=\{\psi_{\lambda,n}:n\in \N\}.
	\end{equation}

	It is shown in \cite[Lemma 4.13]{CQ2025} that
	
	\begin{lemma}[\cite{CQ2025}]\label{Psi-aa}
		Assume $\lambda\in[24,\infty)$. Then   $\Psi_{\lambda}\in \mathcal F(\Omega)$ and for any $n\in \N,$
		\begin{equation}\label{negative-psi}
			\psi_{\lambda,n}(x)\le (1-n)\log2\le 0, \ \ \forall n\in \N, x\in \Omega.
		\end{equation}
	\end{lemma}
	
	\begin{remark}\label{psi-w}
		{\rm
			
			(i)  By the definitions of $\psi_{\lambda,n}$ and $\iota$, for any $w\in \Omega_{n}$ and  $x,y\in [w]$, 
			\begin{equation*}
				\psi_{\lambda,n}(x)=\log|B^{\check a}_{\iota(x)|_{n+1}}(\lambda)|=\log|B^{\check a}_{\iota(w)}(\lambda)|=\log|B^{\check a}_{\iota(y)|_{n+1}}(\lambda)|=\psi_{\lambda,n}(y).
			\end{equation*}
			So for any $w\in \Omega_n,$ it is reasonable to use the following notation
			\begin{equation}\label{def-Psi-w}
				\psi_{\lambda,n}(w):=\log|B^{\check a}_{\iota(w)}(\lambda)|=\psi_{\lambda,n}(x), \ (\forall x\in [w]).
			\end{equation}
			As an immediate consequence, we have the following monotonicity property: For any $n\in \N$, $w\in \Omega_n$ and  $1\le k\le n,$
			\begin{equation}\label{monotone}
				\psi_{\lambda,n}(w)\le \psi_{\lambda,k}(w|_k)\le 0. 
			\end{equation}
			The reason is that $B^{\check a}_{\iota(w)}(\lambda)\subset B^{\check a}_{\iota(w|_k)}(\lambda).$

			(ii) Fix any $u\in \Omega_m$ and $v\in \Omega_n$ with $u\to v$ and  any $x\in [uv]$, we have $x\in [u]$ and $\sigma^mx\in [v]$.
			Hence by \eqref{def-Psi-w} and the almost-additivity of $\Psi_\lambda$, we have 
			\begin{equation*}
				|\psi_{\lambda,m+n}(uv)-\psi_{\lambda,m}(u)-\psi_{\lambda,n}(v)|=
				|\psi_{\lambda,m+n}(x)-\psi_{\lambda,m}(x)-\psi_{\lambda,n}(\sigma^mx)|\le C_{aa}(\Psi_\lambda).
			\end{equation*}
			
			(iii) In view of \eqref{Def-iota-w}, for any $w\in \Omega_{n}$, we also use the following convention:
			\begin{equation}\label{convention-psi-0}
				\psi_{\lambda,0}(w|_0):=
				\begin{cases}
					\log |B^1_{\one(\two,1)_1}(\lambda)|, & \text{ if } \tT_{w_1}\in \{\one,\three\},\\
					\log |B^1_{\three(\one,1)_1}(\lambda)|, & \text{ if } \tT_{w_1}=\two.
				\end{cases}
			\end{equation}
			For any $x\in \Omega$, we use the following convention
			\begin{equation*}
				\psi_{\lambda,0}(x):=\psi_{\lambda,0}(x_1|_0).
			\end{equation*}
		}
	\end{remark}
	
	We will frequently use the notation \eqref{def-Psi-w} and the property (ii)  from now on.
	
	Next we recall the definition of a special function from \cite{CQ2025}, which serves as a bridge between the spectral project and the dynamical object. This function plays  a prominent role in this paper.
	
	Define  a function $\vartheta: \Omega\to [0,\infty) $ as
	\begin{equation}\label{def-var-theta}
		\vartheta(x):=1+(\Pi(x)_1-2)\chi_{\{\two\}}(\tT_{x_1})=
		1+\sum_{j=1}^{\infty}(j-2)\chi_{[(\two,1)_j]}(x).
	\end{equation}
	
	The following statement is implicitly contained in the proof of  \cite[Lemma 6.3]{CQ2025}.
	
	\begin{lemma}[\cite{CQ2025}]\label{Psi-and-vartheta}
		Assume $\lambda\in [24,\infty)$ and  write $\tau_1:=(\lambda-8)/3$ and $\tau_2:=2(\lambda+5).$ Assume $\Pi(x)=a=a_1a_2\cdots$, then  for any $n\ge0$, 
		\begin{equation}\label{main-esti-psi}
			-3\sum_{k=1}^{n}\log a_k-\left[1+\sum_{k=1}^{n}\vartheta(\sigma^{k-1}x)\right]\log \tau_2\le \psi_{\lambda,n}(x)\le \log 4-\left[\sum_{k=1}^{n}\vartheta(\sigma^{k-1}x)\right]\log \tau_1.
		\end{equation}
	\end{lemma}
	
	When applying to $n=0$ and $n=1$ with $a_1=1$, we get 
	
	\begin{corollary}\label{esti-psi-lambda-1}
		For any $\lambda\in [24,\infty)$ and  $e\in \A_1=\Omega_{1,1}$, we have 
		\begin{equation*}
			|\psi_{\lambda,0}(e|_0)|, |\psi_{\lambda,1}(e)|\lesssim_{\lambda,t} 1.
		\end{equation*}
		
	\end{corollary}
	
	\subsubsection{The entropic potential $\Phi$ and related Gibbs measure $\n$}\
	
	Define the entropic potential $\Phi$ on $\Omega$ as
	\begin{equation}\label{phi-poten}
		\phi_n(x):=-3\log q_n(\Pi(x)); \ \ \ \Phi:=\{\phi_n:n\in \N\}.
	\end{equation}
	
	It is shown in \cite[Proposition 4.9 and Theorem 1.3]{CQ2025} that 
	
	\begin{proposition}[\cite{CQ2025}]\label{measure-N}
		(1)	$\Phi\in\mathcal F(\Omega)$. 
		
		(2) There exists a unique Gibbs measure $\n$ of $\Phi$ with   $P(\Phi)=0$ and
		$\Pi_*(\n)=\Gg.$
		
		(3) For each $\lambda\in [24,\infty)$, $(\Psi_\lambda)_\ast(\n)\in (-\infty,0)$ and 
		\begin{equation*}
			d(\lambda)=\frac{\gamma}{-(\Psi_\lambda)_\ast(\n)}.
		\end{equation*}
	\end{proposition}


	\section{ A relativized thermodynamical formalism and its consequence }\label{RTF}
	
	In this section, we will improve the regularity of $\PP_\lambda$ and show  Simon's conjecture as a consequence. The improvement follows from a  relativized thermodynamical formalism.
	
	\subsection{Regularity of $\PP_\lambda$ and Simon's conjecture}\
	
	The main result of this section is  the following improvement of Lemma \ref{regularity-P-lambda-CQ}:
	
	\begin{theorem}\label{regularity-P-lambda}
		For any $\lambda\in [24,\infty)$, $\PP_\lambda: \R^+\to (-\infty,\gamma]$ is a strictly decreasing, strictly convex, $C^1$ homeomorphism satisfying 
		\begin{equation*}
			\PP_\lambda(0)=\gamma;\ \  \PP_\lambda(D(\lambda))=0; \ \ \ \PP_\lambda'(0)=-\frac{\gamma}{d(\lambda)}\ \ \text{ and }\ \   \PP_\lambda'(t)\le -\log2,\ (\forall t\in \R^+).
		\end{equation*}
	\end{theorem}
	
	Simon's conjecture is a direct consequence of this theorem. 
	
	\begin{proof}[Proof of Theorem \ref{main-Simon-conj}]
		By Theorem \ref{regularity-P-lambda}, $\PP_\lambda$ is $C^1$ and  strictly convex on $\R^+$. Hence, the slope of the line passing through $(0,\gamma)$ and $(D(\lambda),0)$ is strictly bigger than $\PP_\lambda'(0)$. Then by Theorem \ref{regularity-P-lambda} again, 
		$$
		-\frac{\gamma}{d(\lambda)}=\PP_\lambda'(0)<-\frac{\gamma}{D(\lambda)}.
		$$
		So we conclude that $d(\lambda)<D(\lambda)$.
	\end{proof}
	
	The rest of this section is devoted to the proof of Theorem \ref{regularity-P-lambda}.
	
	Let us give an outline of the proof. In the classical case (i.e. the space $\Sigma$ is compact), the differentiability of pressure function follows from the uniqueness of the related equilibrium state (see for example \cite{Barreira2006}). Here we do the same thing, but in the noncompact setting and for relativized pressure function. More precisely, at first, we will express  $\PP_\lambda(t)$ as the relativized pressure of $t\Psi_\lambda$ (Section \ref{sec-equivalent-def}). Then we show that the relativized version of variational principle holds for $t\Psi_\lambda$ and it admit a unique relativized equilibrium state $\n_{\lambda,t}$ (Section \ref{sec-relative-VP}). Now by adapting the classical argument, we obtain the desired regularity of $\PP_\lambda$ ( Section \ref{sec-regul-PHL}).

	\subsection{Equivalent definitions of $\PP_\lambda$}\label{sec-equivalent-def}\

	\subsubsection{A variation of $\{\QQ(\cdot,\lambda,t,n): n\in \N\}$}\
	
	To better suit the global symbolic space $(\Omega,\sigma)$, we introduce a family of  potentials $Q_{\lambda,t}$ on $\N^\N$, which are  slight modifications of $\{\QQ(\cdot,\lambda,t,n): n\in \N\}$. We will see later that this new family of potentials play  important roles in the construction of certain special Gibbs measures on $\Omega$.
	
	Fix $(\lambda,t)\in [24,\infty)\times \R$, define a potential on $\N^\N$ as
	\begin{equation}\label{Q-t-lambda}
		q_{\lambda,t,n}(a):=\log\sum_{w\in \Omega_{a,n}}e^{t\psi_{\lambda,n}(w)} \ \ \text{ and }\ \  Q_{\lambda,t}:=\{q_{\lambda,t,n}: n\in \N\},
	\end{equation}
	where $\psi_{\lambda,n}(w)$ is defined by \eqref{def-Psi-w}.
	
	The relation between $Q_{\lambda,t}$ and $\{\QQ(\cdot,\lambda,t,n): n\in \N\}$ is as follows:
	
	\begin{lemma}\label{relation-two-Q}
		For any $(\lambda,t,n,a)\in [24,\infty)\times\R\times \N\times \N^\N$, 
		\begin{equation*}
			q_{\lambda,t,n}(a)=\QQ(\check a,\lambda,t,n+1).
		\end{equation*}
	\end{lemma}
	
	\begin{proof}
		By \eqref{Q-t-lambda}, \eqref{def-Psi-w}, \eqref{iota-Omega-a-n} and \eqref{def-Q}, 
		\begin{align*}
			q_{\lambda,t,n}(a)=& \log\sum_{w\in \Omega_{a,n}}e^{t\psi_{\lambda,n}(w)}=\log\sum_{w\in \Omega_{a,n}}|B^{\check a}_{\iota(w)}(\lambda)|^t\\
			=&\log\sum_{w\in \Omega_{n+1}^{\check a}}|B^{\check a}_{w}(\lambda)|^t=\QQ(\check a,\lambda,t,n+1).
		\end{align*}
	\end{proof}
	
	Compare with Lemma \ref{sub-additive}, one expects  that $Q_{\lambda,t}$ is almost sub-additive. Indeed, it is the case and one can say more:
	
	\begin{lemma}\label{a-a-Q-lambda-t}
		For any $(\lambda,t)\in [24,\infty)\times \R^+$, we have $Q_{\lambda,t}\in \mathcal F(\N^\N)$ with $C_{bv}(Q_{\lambda,t})=0$ and $q_{\lambda,t,1}^+\in L^1(\Gg)$.
	\end{lemma}
	
	The proof of this lemma is a bit involved and will be given in Section \ref{sec-proof-a-a-Q-lambda-t}.
	
	Now we obtain the following equivalent definition of $\PP_\lambda$:
	
	\begin{proposition}\label{equiv-def-P-lambda-t-I}
		For any $(\lambda,t)\in [24,\infty)\times \R^+$, 
		\begin{equation*}
			\PP_\lambda(t)=(Q_{\lambda,t})_\ast(\Gg)=\lim_{n\to\infty}\frac{1}{n}
			\int_{\N^\N}q_{\lambda,t,n}(a)d\Gg(a).
		\end{equation*}
	\end{proposition}
	
	\begin{proof}
		By Lemmas \ref{sub-additive}, \ref{a-a-Q-lambda-t} and Kingman's ergodic theroem, there exists $\mathbb G\subset \N^\N$ of full $\Gg$-measure such that for any $a\in \mathbb G$, we have 
		\begin{equation*}
			\frac{q_{\lambda,t,n}(a)}{n}\to (Q_{\lambda,t})_\ast(\Gg) \ \ \text{ and }\ \ 
			\frac{\QQ(a,\lambda,t,n)}{n}\to \PP_\lambda(t).
		\end{equation*}
		Since $\Gg(\mathbb G\cap S^{-1}(\mathbb G)\cap [1])=\Gg([1])>0$, there exists $b\in \mathbb G\cap S^{-1}(\mathbb G)\cap [1]$. Thus $b=1a=\check a$ for some $a\in \mathbb G.$ Now by Lemma \ref{relation-two-Q}, we get
		\begin{equation*}
			\PP_\lambda(t)=\lim_{n\to\infty} \frac{\QQ(b,\lambda,t,n+1)}{n+1}=\lim_{n\to\infty} \frac{\QQ(\check a,\lambda,t,n+1)}{n}=\lim_{n\to\infty}\frac{q_{\lambda,t,n}(a)}{n}= (Q_{\lambda,t})_\ast(\Gg).
		\end{equation*}
	\end{proof}

	\subsubsection{Relativized topological pressure }\
	
	In the following we give another equivalent definition of $\PP_\lambda$ and explain why $\PP_\lambda$ is called relativized pressure function.
	
	Assume $U=\{u_n: n\in \N\}\in \mathcal F(\Omega)$. The {\it  relativized topological pressure} of $U$ is defined as:
	\begin{equation*}
		P_{\Gg}(U):=\lim_{n\to\infty}\frac{1}{n}\int_{\N^\N}\log\sum_{w\in \Omega_{a,n}}e^{u_n(x_w)}d\Gg(a),\ \ \text{ where }\  \ x_w\in [w]_a,
	\end{equation*}
	providing the limit exists. We note that, due to the bounded variation of $U$, the limit (if exists) is independent of the choice of $x_w\in [w]_a$.
	
	Now we have the following equivalent definition of $\PP_\lambda$:
	
	\begin{proposition}\label{equiv-def-P-lambda-t-II}
		For any $(\lambda,t)\in [24,\infty)\times \R$, the relativized topological pressure of $t\Psi_\lambda$ exists. Moreover, 
		\begin{equation*}
			P_\Gg(t\Psi_\lambda)=
			\begin{cases}
				\PP_\lambda(t), & \mbox{if } t\ge0,\\
				+\infty, & \mbox{if } t<0.
			\end{cases}
		\end{equation*}
	\end{proposition}
	
	\begin{proof} 
		Fix $\lambda\ge24.$
		At first assume $t\ge0$. By Remark \ref{psi-w} (i) and \eqref{Q-t-lambda}, for any $a\in \N^\N,$
		\begin{align}\label{t-Psi-lambda}
			\log\sum_{w\in \Omega_{a,n}}e^{t\psi_{\lambda,n}(x_w)}=\log\sum_{w\in \Omega_{a,n}}e^{t\psi_{\lambda,n}(w)}=q_{\lambda,t,n}(a).
		\end{align}
		So by Proposition \ref{equiv-def-P-lambda-t-I}, 
		\begin{equation*}
			\PP_\lambda(t)=\lim_{n\to\infty}\frac{1}{n}
			\int_{\N^\N}q_{\lambda,t,n}(a)d\Gg(a) =\lim_{n\to\infty}\frac{1}{n} \int_{\N^\N}\log\sum_{w\in \Omega_{a,n}}e^{t\psi_{\lambda,n}(x_w)}d\Gg(a)=P_\Gg(t\Psi_\lambda).
		\end{equation*}
		
		Next assume $t<0.$ For any $a\in \N^\N$ and $n\in \N$, define
		\begin{equation*}
			w_{a,n}:=
			\begin{cases}
				\prod_{j=1}^{k}(\one,1)_{a_{2j-1}}(\two,1)_{a_{2j}}, & \mbox{if } n=2k, \\
				\left(\prod_{j=1}^{k}(\one,1)_{a_{2j-1}}(\two,1)_{a_{2j}}\right)(\one,1)_{a_{2k+1}}, & \mbox{if } n=2k+1.
			\end{cases}
		\end{equation*}
		Then $w_{a,n}\in \Omega_{a,n}$ and by Lemma \ref{Psi-and-vartheta}, for any $x\in [w_{a,n}]$,
		\begin{equation*}
			\psi_{\lambda,n}(w_{a,n})=\psi_{\lambda,n}(x)\le\log4-\left[\sum_{k=1}^n
			\vartheta(\sigma^{k-1}(x))\right]\log\tau_1\le\log4-\left[\sum_{j=1}^{[n/2]}(a_{2j}-1)\right]\log \tau_1.
		\end{equation*}
		Since $t<0,$ we have
		\begin{align*}
			\frac{1}{n}\int_{\N^\N}\log\sum_{w\in \Omega_{a,n}}e^{t\psi_{\lambda,n}(x_w)}d\Gg(a) \ge&\frac{1}{n}\int_{\N^\N}t\psi_{\lambda,n}(w_{a,n})d\Gg(a)\\
			\ge&\frac{t\log4}{n}-t\log \tau_1 \int_{\N^\N}\frac{\sum_{j=1}^{[n/2]}(a_{2j}-1)}{n}dG(a).
		\end{align*}
		Now by Fatou's lemma and Proposition \ref{CF-basic} (1), we conclude that $P_\Gg(t\Psi_\lambda)=+\infty.$
	\end{proof}
	
	\begin{remark}\label{rem-P-lambda-t}
		{\rm
			By Proposition \ref{equiv-def-P-lambda-t-II}, $\PP_\lambda(t)$ is exactly the relativized topological pressure of $t\Psi_\lambda$ for $t\in \R^+.$ Due to this, it is natural to extend the definition of $\PP_\lambda$ to $\R$ by setting $\PP_\lambda(t)=+\infty$ for any $t<0.$ We will adopt this convention from now on.
		}
	\end{remark}
	
	\subsection{Relativized thermodynamical formalism}\label{sec-relative-VP}\
	
	Proposition \ref{equiv-def-P-lambda-t-II} enable us to study $\PP_\lambda$ by relativized thermodynamical formalism. Let us start with the basic definitions and properties of relativized metric entropy of measures.

	\subsubsection{Relativized metric entropy}\

	In this section, we briefly recall the theory of  relativized entropy of measures. For more detail, 
	we  refer to \cite[Section 2.1]{Kifer1986}.
	
	Recall that $(\N^\N,S)$ is a factor of $(\Omega,\sigma)$ via the factor map $\Pi:\Omega\to \N^\N$. Given $\mu\in \mathcal M(\Omega)$, the {\it relativized metric entropy} of $\mu$ is defined as 
	\begin{equation*}\label{relative-entropy}
		h_\mu(\sigma|S):=h_\mu(\sigma|\Pi^{-1}(\B_{\N^\N})),
	\end{equation*}
	where $\B_{\N^\N}$ is the Borel $\sigma$-field on $\N^\N.$  
	
	Define a family of partitions of $\Omega$ as follows:
	\begin{equation}\label{generator}
		\xi=\{[w]: w\in \Omega_{1}\};\ \  \ \xi^n:=\bigvee_{i=0}^{n-1}\sigma^{-i}(\xi)=\{[w]: w\in \Omega_{n}\}.
	\end{equation}
	Notice that $\xi$ is a generator of $\BB_\Omega$. So by \cite[Section 2.1, Lemma 1.5]{Kifer1986}, 
	\begin{equation*}\label{compute-relative-entropy}
		h_\mu(\sigma|S)=\lim_{n\to\infty}\frac{1}{n}H_\mu(\xi^n|\Pi^{-1}(\B_{\N^\N})).
	\end{equation*}
	
	The famous Abramov-Rokhlin formula relates the classical metric entropy and the relativized one in the following way:
	
	\begin{theorem}[\cite{AR1962,BC1992}]\label{Abramov-Rokhlin}
		Assume $\mu\in \mathcal M(\Omega)$ and write $\nu:=\Pi_\ast(\mu)$. Then 
		\begin{equation*}
			h_\mu(\sigma)=h_\nu(S)+h_\mu(\sigma|S).
		\end{equation*}
		(Both sides may be $\infty.$)
	\end{theorem}
	
	For us, the measure $\mu\in \M(\Omega)$ with marginal $\Gg$ is particularly useful. So we define 
	\begin{equation*}\label{M-G-Omega}
		\M_{\Gg}(\Omega):=\{\mu\in \M(\Omega): \Pi_\ast(\mu)=\Gg\}.
	\end{equation*}
	
	\begin{lemma}\label{compact-M-G-Omega}
		The set $\M_\Gg(\Omega)$ is compact in  weak-star topotogy.
	\end{lemma}
	
	\begin{proof}
		Assume $\mu_n\in \M_\Gg(\Omega), \mu\in \M(\Omega)$ and $\mu_n\rightharpoonup\mu.$ Fix any $\vec{a}\in \N^n$, the cylinder $[\vec a]$ is both open and closed, so $\chi_{[\vec a]}\in C_b(\N^\N)$. Hence  
		$$
		\Pi_\ast(\mu)([\vec a])=\mu(\Pi^{-1}([\vec a]))=\mu(\chi_{[\vec a]}\circ \Pi)=\lim_{n\to\infty}\mu_n(\chi_{[\vec a]}\circ \Pi)=\Pi_\ast(\mu_n)([\vec a])=\Gg([\vec a]).
		$$
		Since the cylinders generate $\mathcal B_{\N^\N}$, we conclude that  $\mu\in \M_\Gg(\Omega)$. Thus $\M_\Gg(\Omega)$ is closed.
		
		Now we show that $\M_\Gg(\Omega)$ is tight. For any $k\in \N$, define $C_k:=\bigcup_{1\le i\le k}[i]\subset \N^\N$. For any $\varepsilon\in (0,1)$ and any $n\in \N$, choose $k_n\in \N$ such that $\Gg(C_{k_n})\ge 1-\varepsilon/2^n.$ Define
		\begin{equation*}
			K:=\prod_{n=1}^{\infty}\{1,2,\cdots,k_n\}=\bigcap_{n=1}^\infty S^{-(n-1)}(C_{k_n})\subset \N^\N.
		\end{equation*}
		By Tychonoff theorem, $K$ is compact. Since $\Gg$ is $S$-invariant, we have
		\begin{equation*}
			\Gg(K^c)=\Gg\left(\bigcup_{n=1}^\infty \Big(S^{-(n-1)}(C_{k_n})\Big)^c\right)\le \sum_{n=1}^\infty \Big(1-\Gg(C_{k_n})\Big)\le \varepsilon.
		\end{equation*}
		Let $\hat K:=\Pi^{-1}(K)$. Then at first, $\hat K$ is closed in $\Omega$. Moreover
		$$
		\hat K\subset \prod_{n=1}^{\infty} \bigcup_{1\le i\le k_n}\A_i=:\tilde K\subset \A^\N.
		$$
		By Tychonoff theorem, $\tilde K$ is compact. So we conclude that $\hat K$ is also compact. Now for any $\mu\in \M_\Gg(\Omega)$, we have
		$$
		\mu(\hat K)=\mu(\Pi^{-1}( K))=\Gg(K)\ge 1-\varepsilon.
		$$
		So $\M_\Gg(\Omega)$ is tight. Since it is also closed, we conclude that $\M_\Gg(\Omega)$ is compact(see for example \cite[Chapter II, Theorem 6.7]{Parthasarathy1967}). 
	\end{proof}

		\subsubsection{Relativized variational principle and its applications}\
		
		By Lemma \ref{Psi-aa} and \eqref{integral-operator}, for any $\lambda\ge24$ and $\mu\in \M(\Omega)$, $(\Psi_\lambda)_\ast(\mu)$ is well-defined and 
		\begin{equation}\label{Psi-lambda-mu-upper}
			(\Psi_\lambda)_\ast(\mu)=\inf_{k\in \N}\int_{\Omega}\frac{\psi_{\lambda,k}+C_{aa}(\Psi_\lambda)}{k}d\mu\le -\log2.
		\end{equation}
		
		Now we can state the following relativized variational principle for $t\Psi_\lambda.$ 
		
		\begin{theorem}\label{relative-variational-principle}
			For any $(\lambda,t)\in [24,\infty)\times\R^+$, the following variational principle holds:
			\begin{equation*}
				\PP_\lambda(t)=P_\Gg(t\Psi_\lambda)=\sup\{h_\mu(\sigma|S)+t(\Psi_\lambda)_\ast(\mu):\mu\in \mathcal M_\Gg(\Omega)\}.
			\end{equation*}
			(We use the convention: $0\cdot(-\infty)=0$.) Moreover, there exists a  unique measure in $\mathcal M_\Gg(\Omega),$ denoted by $\n_{\lambda,t},$ such that the above supremum is attained at $\n_{\lambda,t}$.   
		\end{theorem}
		
		\begin{remark}
			{\rm 
				(i) Compare with Theorem \ref{variation-IY}(4), we do not need the condition 
				$(\Psi_{\lambda})_*(\mu)\neq-\infty$ for $\mu\in\mathcal{M}_{\Gg}(\Omega)$, since the relativized variational principle itself implies that $h_{\mu}(\sigma|S)<\infty$, see Corollary \ref{bounded-entropy} below. 
				
				(ii) We call $\mu\in M_\Gg(\Omega)$ a {\it relativized equilibrium state} for $t\Psi_\lambda$ if
				$$\PP_\lambda(t)=h_\mu(\sigma|S)+t(\Psi_\lambda)_\ast(\mu).$$
			Theorem \ref{relative-variational-principle} ensures  that the  relativized equilibrium state for $t\Psi_\lambda$ exists and is unique. We will construct such a measure in Section \ref{a family measure}.}
		\end{remark}

		At first  we apply Theorem \ref{relative-variational-principle} to obtain the following estimate:
		\begin{corollary}\label{bounded-entropy}
			For any $\mu\in \M_\Gg(\Omega)$, one has 
			\begin{equation*}
				0\le h_\mu(\sigma|S)\le \gamma\qquad\text{and}\qquad 		2\gamma\le h_\mu(\sigma)\le 3\gamma.
			\end{equation*}
			Furthermore, we have $h_\n(\sigma)=3\gamma$ and $h_\n(\sigma|S)=\gamma$.
		\end{corollary}
		
		\begin{proof}
		 Take $t=0$.	By Theorem \ref{relative-variational-principle} and Theorem \ref{regularity-P-lambda},
			\begin{equation*}
				\gamma=\PP_\lambda(0)=\sup\{h_{\mu}(\sigma|S)+0\cdot(\Psi_{\lambda})_*(\mu):\mu\in\mathcal{M}_{\Gg}(\Omega)\}=\sup\{h_{\mu}(\sigma|S):\mu\in\mathcal{M}_{\Gg}(\Omega)\}.
			\end{equation*}
			So for any $\mu\in\mathcal{M}_{\Gg}(\Omega)$, we have that $0\leq h_{\mu}(\sigma|S)\leq\gamma$. By  Theorem \ref{Abramov-Rokhlin} and Proposition \ref{CF-basic}(2), we have
			$$	2\gamma\le h_\mu(\sigma)=h_\Gg(S)+h_\mu(\sigma|S)\le 3\gamma.$$
			
			For any $x\in \Omega$, write $a=\Pi(x)$. By \cite[(4.18)]{CQ2025}, we have that $\n([x|_n])\sim q_n(a)^{-3}.$ Since  $\Pi_\ast(\n)=\Gg$, by Theorem \ref{Levy-Khinchin}, for $\n$-a.e. $x\in \Omega$, one has
			\begin{equation*}
				\lim_{n\to\infty}-\frac{\log \n([x|_n])}{n}=\lim_{n\to\infty} \frac{3\log q_n(a)}{n}=3\gamma.
			\end{equation*}
			Then by Shannon-McMillan-Breiman Theorem (see for example \cite[Theorem 9.3.1]{VO2016}), $h_\n(\sigma)=3\gamma.$ Now by Theorem \ref{Abramov-Rokhlin} and Proposition \ref{CF-basic}(2) agian,
			\begin{equation*}
				h_\n(\sigma|S)=h_\n(\sigma)-h_\Gg(S)=\gamma.
			\end{equation*}
			So the result follows.
		\end{proof}
		As another application of Theorem \ref{relative-variational-principle}, we can improve the regularity of $\PP_\lambda$.
	
	\begin{corollary}\label{continuity-P-lambda}
		$\PP_\lambda$ is continuous on $\R^+$.
	\end{corollary}
	\begin{proof}
		By Lemma \ref{regularity-P-lambda-CQ}, we only need to show that $\PP_\lambda$ is continuous at $0$. By Lemma \ref{regularity-P-lambda-CQ}, $\PP_\lambda$ is strictly decreasing on $\R^+$, so
		\begin{equation*}
			\limsup_{t\to0^+}\PP_\lambda(t)\le \PP_\lambda(0)=\gamma.
		\end{equation*}
		By Proposition \ref{measure-N}, we see that $\n\in \M_\Gg(\Omega)$ and  $(\Psi_\lambda)_\ast(\n)\in \R.$ By Theorem \ref{relative-variational-principle} and Corollary \ref{bounded-entropy}, for any $t\ge0$ we have
		\begin{equation*}
			\PP_{\lambda}(t)\geq h_{\n}(\sigma|S)+t(\Psi_{\lambda})_*(\n)=\gamma+t(\Psi_{\lambda})_*(\n).
		\end{equation*}
		Hence we have $\liminf_{t\to0^+}\PP_\lambda(t)\ge \gamma.$ So $\PP_\lambda$ is continuous at $0$.
	\end{proof}

    The rest of Section \ref{sec-relative-VP} is devoted to the proof of Theorem \ref{relative-variational-principle}.
    
	\subsubsection{A family of relativized equilibrium states}\label{a family measure}\
	
	Define $\Upsilon:=\{\upsilon_n: n\in \N\}$  on $\N^\N$ as
	\begin{equation*}\label{def-Phi-star}
		\upsilon_n(a):=-2\log q_n(a).
	\end{equation*}
	It is seen that $\upsilon_n$ is continuous. So $\Upsilon$ is a potential on $\N^\N$.
	
	For any  $(\lambda,t)\in [24,\infty)\times\R^+$, define
	\begin{equation}\label{Phi-t-lambda}
		\Phi_{\lambda,t}:=\Upsilon\circ \Pi+t\Psi_\lambda-Q_{\lambda,t}\circ \Pi.
	\end{equation}
	Or equivalently, 
	\begin{equation*}
		\Phi_{\lambda,t}=\{\phi_{\lambda,t,n}:n\in \N\} \ \ \ \text{ where }\ \ \ \phi_{\lambda,t,n}:=\upsilon_n\circ \Pi+t\psi_{\lambda,n}-q_{\lambda,t,n}\circ \Pi.
	\end{equation*}
	
	We have
	
	\begin{proposition}\label{n-t-lambda}
		Fix any $(\lambda,t)\in [24,\infty)\times\R^+$. Then the following hold:
		
		(1) $\Upsilon\in \mathcal F(\N^\N)$ and $\Upsilon_\ast(\Gg)=-2\gamma.$  $\Phi_{\lambda,t}\in \mathcal F(\Omega)$ with $C_{bv}(\Phi_{\lambda,t})=0$.
		
				(2) The following variational principle holds:
			\begin{equation*}
				P(\Phi_{\lambda,t})=\sup\{h_{\mu}(\sigma)+(\Phi_{\lambda,t})_*(\mu):\mu\in\mathcal{M}(\Omega)\ \text{with}\ (\Phi_{\lambda,t})_*(\mu)\neq-\infty\}\in \R.
			\end{equation*}

			 (3) $\Phi_{\lambda,t}$ admits a unique Gibbs measure $\n_{\lambda,t}$, which is ergodic and is the unique equilibrium state for $\Phi_{\lambda,t}$. Moreover, $P(\Phi_{\lambda,t})=0$ and   $\Pi_\ast(\n_{\lambda,t})=\Gg$.
		
		(4) $\Phi_{\lambda,0}\sim \Phi$. Hence $\n_{\lambda,0}=\n$.

		(5) If  $s,t\in \R^+$ and $s\ne t$, then $\n_{\lambda,s}\ne \n_{\lambda,t}.$
	\end{proposition}
	
	\begin{proof}
		(1) By Lemma \ref{q-n} (1), $\Upsilon$ is almost-additive. By Remark \ref{q-n-vec-a}, $q_n(a)=q_n(b)$ if $a|_n=b|_n$, so $\Upsilon$ has bounded variation with $C_{bv}(\Upsilon)=0.$ Hence $\Upsilon\in \mathcal F(\N^\N).$ By Kingman's ergodic theorem and Theorem \ref{Levy-Khinchin}, $\Upsilon_\ast(\Gg)=-2\gamma.$

		Combining with $\Pi\circ \sigma=S\circ \Pi,$ it is seen that $\Upsilon\circ \Pi\in \mathcal F(\Omega)$. Since $Q_{\lambda,t}\in \mathcal F(\N^\N)$ , by the same reason, $Q_{\lambda,t}\circ \Pi\in \mathcal F(\Omega).$ Since $\Psi_\lambda\in \mathcal F(\Omega)$ and $\mathcal F(\Omega)$ is a linear space, we conclude that $\Phi_{\lambda,t}\in \mathcal F(\Omega).$ $C_{bv}(\Phi_{\lambda,t})=0$ follows from the fact that $C_{bv}(\Upsilon)=C_{bv}(\Psi_\lambda)=C_{bv}(Q_{\lambda,t})=0$.
		
				(2) Let us check the condition \eqref{condi-gibbs}. Notice that $\Omega_1=\A$ and $\Omega_{a,1}=\A_{a_1}$. So we have
			\begin{align*}
				&\sum_{e\in \mathscr A} \sup\left\{\exp(\phi_{\lambda,t,1}(x)):x\in [e]\right\} \\ =&\sum_{k=1}^{\infty}\sum_{e\in \A_k}\exp\left(-2\log k+t\psi_{\lambda,1}(e) -\log \sum_{e'\in \A_k}e^{t\psi_{\lambda,1}(e')}\right)
				=\sum_{k=1}^{\infty}k^{-2}<\infty.
			\end{align*}
           By Remark \ref{rem-gibbs}(i), Remark \ref{IM-remark} (iii) and Theorem \ref{variation-IY}(3) and (4),
             we have 
             $$P(\Phi_{\lambda,t})=\sup\{h_{\mu}(\sigma)+(\Phi_{\lambda,t})_*(\mu):\mu\in\mathcal{M}(\Omega)\ \text{with}\ (\Phi_{\lambda,t})_*(\mu)\neq-\infty\}\in \R.$$

		(3) By Proposition \ref{mixing-BIP}, $(\Omega,\sigma)$ is topologically mixing and has BIP property. Since  \eqref{condi-gibbs} holds, by Theorem \ref{IY-exist-Gibbs}, $\Phi_{\lambda,t}$ admits a unique Gibbs measure, which is ergodic and is the unique equilibrium state for $\Phi_{\lambda,t}$. We denote this measure by $\n_{\lambda,t}$. 
        
        Now we compute $P=P(\Phi_{\lambda,t})$. Fix any  $n\in\N$ and $w\in \Omega_n$, assume $\Pi(w)=\vec{a}.$ By the Gibbs property of $\n_{\lambda,t}$ and  the fact that $C_{bv}(\Phi_{\lambda,t})=0$, we have
		\begin{equation}\label{mu-[w]}	
			\n_{\lambda,t}([w])\sim
			\frac{\exp(\phi_{\lambda,t,n}(x_w))}{\exp(nP)}
			=\frac{\exp(\upsilon_n(\vec a))}{\exp(nP)}\cdot \frac{\exp(t\psi_{\lambda,n}(w))}{\sum_{u\in\Omega_{\vec a,n}}\exp(t\psi_{\lambda,n}(u))}.
		\end{equation}
		Denote $\nu_{\lambda,t}=\Pi_*(\n_{\lambda,t})$.  By \eqref{mu-[w]} and Lemma \ref{q-n} (2), we have
		\begin{align}\label{nu-[a]}	
			\nu_{\lambda,t}([\vec{a}])=\sum_{w\in\Omega_{\vec a,n}}\n_{\lambda,t}([w])
			\sim\exp(\upsilon_n(\vec a)-nP)\sim \Gg([\vec a])e^{-nP}.
		\end{align}
		Consequently, we have
		$$
		1=\sum_{\vec{a}\in\N^n}\nu_{\lambda,t}([\vec{a}])\sim
		\sum_{\vec{a}\in \N^n}\Gg([\vec a])e^{-nP}\sim e^{-nP}.
		$$
		So  $P=P(\Phi_{\lambda,t})=0$.
        
        Now, \eqref{nu-[a]} implies that $\Gg\asymp\nu_{\lambda,t}$. Since $\n_{\lambda,t}$ is ergodic, so is $\nu_{\lambda,t}$. We know that  $\Gg$ is ergodic, so $\Gg=\nu_{\lambda,t}=\Pi_*(\n_{\lambda,t})$.
		
		(4) By the definition and Lemma \ref{number-Omega-a-n}, we have
		\begin{align*}
			\phi_{\lambda,0,n}(x)&=\upsilon_n(\Pi(x))-q_{\lambda,0,n}(\Pi(x))=-2\log q_n(\Pi(x))-\log \#\Omega_{\Pi(x),n}\\
			&=-3\log q_n(\Pi(x))+O(1)=\phi_n(x)+O(1).
		\end{align*}
		That is, 
		$
		\Phi_{\lambda,0}\sim\Phi.
		$
		By Remark \ref{rem-gibbs} (ii), they admit the same Gibbs measure, i.e. $\n_{\lambda,0}=\n.$
		
		(5)  Assume $s,t\in \R^+$ are such that   $\n_{\lambda,s}=\n_{\lambda,t}$. By the Gibbs property   \eqref{mu-[w]} and \eqref{t-Psi-lambda},   for any  $  a\in \N^\N, n\in\N, w\in\Omega_{a,n}$, we have
		\begin{align*}
			\n_{\lambda,t}([w])\sim &\exp(\upsilon_n(a)) \cdot \frac{\exp(t\psi_{\lambda,n}(w))}{\exp(q_{\lambda,t,n}(a))}.
		\end{align*}
		Similarly, we have  
		\begin{align*}
			\n_{\lambda,s}([w])\sim &\exp(\upsilon_n(a)) \cdot \frac{\exp(s\psi_{\lambda,n}(w))}{\exp(q_{\lambda,s,n}(a))}.
		\end{align*} 
		Since $\n_{\lambda,s}=\n_{\lambda,t},$ for any $a$ and any $w\in \Omega_{a,n}$,
		\begin{equation*}
			|(t-s)\psi_{\lambda,n}(w)-(q_{\lambda,t,n}(a)-q_{\lambda,s,n}(a))|\lesssim 1.
		\end{equation*}
		Consequently, for any $a\in \N^\N,$ and any $v,w\in \Omega_{a,n}$, we have 
		\begin{equation}\label{t-s-bdd}
			|(t-s)(\psi_{\lambda,n}(v)-\psi_{\lambda,n}(w))|\lesssim 1.
		\end{equation}
		
		Now take $m\ge3,$ $a=m^\infty,n=2k, v=((\mathbf{1},1)_m(\mathbf{2},1)_m)^{k},\  w=((\mathbf{3},1)_m(\mathbf{3},1)_m)^{k}$. By Lemma \ref{Psi-and-vartheta}, 
		\begin{equation*}
			\psi_{\lambda,2k}(v)\le \log4-k(m-1)\log \tau_1;\ \ \ \psi_{\lambda,2k}(w)\ge-6k\log m-(2k+1)\log \tau_2.
		\end{equation*}
		Consequently, 
		\begin{equation*}
			\psi_{\lambda,2k}(w)-\psi_{\lambda,2k}(v)\ge k\left((m-1)\log\tau_1-6\log m-3\log\tau_2\right)-\log4\to \infty, \ (m\to\infty).
		\end{equation*}
		Combining with \eqref{t-s-bdd}, we conclude that $s=t.$
	\end{proof}

	Now we are ready for the  proof of Theorem \ref{relative-variational-principle}:
    
		\begin{proof}[Proof of Theorem \ref{relative-variational-principle}]
			Assume $\mu\in\mathcal{M}_\Gg(\Omega)$, by Proposition \ref{n-t-lambda}(1) and Proposition \ref{equiv-def-P-lambda-t-I},  for all $(\lambda,t)\in[24,\infty)\times\R^+$, we have
			\begin{equation}\label{AR-formular}
				(\Upsilon\circ \Pi)_\ast(\mu)=(\Upsilon)_\ast(\Gg)=-2\gamma;\ \ (Q_{\lambda,t}\circ \Pi)_\ast(\mu)=(Q_{\lambda,t})_\ast(\Gg)=\PP_\lambda(t).
			\end{equation}
		If  $t=0$, by \eqref{Phi-t-lambda},
        $$(\Phi_{\lambda,0})_*(\mu)=-2\gamma-\PP_{\lambda}(0)=-3\gamma.$$
        By Proposition \ref{n-t-lambda}(3), for all $\mu\in\mathcal{M}_{\Gg}(\Omega)$,
        \begin{equation}\label{bd-entropy}
        0\leq h_{\mu}(\sigma)\leq P(\Phi_{\lambda,0})-(\Phi_{\lambda,0})_*(\mu)=3\gamma.
        \end{equation}
        Still by Proposition \ref{n-t-lambda}(3),  $\n_{\lambda,t}\in\mathcal{M}_{\Gg}(\Omega)$ and 
        \begin{equation}\label{equilibrium}
            h_{\mu}(\n_{\lambda,t})+(\Phi_{\lambda,t})_*(\n_{\lambda,t})=P(\Phi_{\lambda,t})=0.
        \end{equation} 
        In particular, we have 
        \begin{equation}\label{finite-value}
            (\Phi_{\lambda,t})_*(\n_{\lambda,t})\in [-3\gamma,0].
        \end{equation}
		
			By equation \eqref{AR-formular}, Theorem \ref{Abramov-Rokhlin} and Proposition \ref{CF-basic}(2), we have
			\begin{align}
				h_{\mu}(\sigma)+(\Phi_{\lambda,t})_*(\mu)&=h_\mu(\sigma)+(\Upsilon\circ \Pi)_\ast(\mu)+t(\Psi_\lambda)_\ast(\mu)-(Q_{t,\lambda}\circ \Pi)_\ast(\mu)\notag\\
				&=h_\mu(\sigma)-2\gamma+t(\Psi_\lambda)_\ast(\mu)-\PP_\lambda(t)\notag\\
				&=h_{\mu}(\sigma|S)+t(\Psi_\lambda)_\ast(\mu)-\PP_\lambda(t).\label{Phi-Psi-connect}
			\end{align}
			Now by Proposition \ref{n-t-lambda}(2) and (3), \eqref{bd-entropy} and \eqref{finite-value},
			\begin{align*}
				0&=\sup\{h_{\mu}(\sigma)+(\Phi_{\lambda,t})_*(\mu):\mu\in\mathcal{M}(\Omega)\ \text{with}\ (\Phi_{\lambda,t})_*(\mu)\neq-\infty\}\\
				&\geq\sup\{h_{\mu}(\sigma)+(\Phi_{\lambda,t})_*(\mu):\mu\in \mathcal M_\Gg(\Omega)\ \text{with}\ (\Phi_{\lambda,t})_*(\mu)\neq-\infty\}\\
				&=\sup\{h_{\mu}(\sigma)+(\Phi_{\lambda,t})_*(\mu):\mu\in \mathcal M_\Gg(\Omega)\}.
			\end{align*}
			Combines with \eqref{Phi-Psi-connect}, we get
			\begin{equation*}
				\sup\{h_\mu(\sigma|S)+t(\Psi_\lambda)_\ast(\mu):\mu\in \mathcal M_\Gg(\Omega)\}\leq\PP_{\lambda}(t).
			\end{equation*}
			On the other hand, by \eqref{Phi-Psi-connect} and \eqref{equilibrium}, 
			\begin{equation*}
				h_{\n_{\lambda,t}}(\sigma|S)+t(\Psi_\lambda)_\ast(\n_{\lambda,t})=\PP_{\lambda}(t).
			\end{equation*}
			So we must have
			\begin{equation*}
				\PP_\lambda(t)=P_\Gg(t\Psi_\lambda)=\sup\{h_\mu(\sigma|S)+t(\Psi_\lambda)_\ast(\mu):\mu\in \mathcal M_\Gg(\Omega)\}.
			\end{equation*}
            
			By \eqref{Phi-Psi-connect}, if $\mu$ attains the supremum above, then $\mu$ is a equilibrium state of $\Phi_{\lambda,t}$. By  Proposition \ref{n-t-lambda}(3), such $\mu$ is unique, which is exactly $\n_{\lambda,t}$.
		\end{proof}

	\begin{remark}
		{\rm
			As a direct consequence, 
			for any $(\lambda,t)\in [24,\infty)\times\R^+$, we have 
			\begin{equation}\label{relation-P-H-L}
				\PP_\lambda(t)=h_{\n_{\lambda,t}}(\sigma|S)+t(\Psi_\lambda)_\ast(\n_{\lambda,t}).
			\end{equation}
			Since $\PP_\lambda(t)\in (-\infty,\gamma]$ and $h_{\n_{\lambda,t}}(\sigma|S)\in [0,\gamma]$, combine with \eqref{Psi-lambda-mu-upper}, we conclude that $(\Psi_\lambda)_\ast(\n_{\lambda,t})\in (-\infty,-\log2].$
			
		}
	\end{remark}
	
	\subsection{Regularity of $\PP_\lambda$}\label{sec-regul-PHL}\
	
	In this part, we prove Theorem \ref{regularity-P-lambda}. The main tool is the relativized variational principle   and the relativized equilibrium state $\n_{\lambda,t}$. The  idea is as follows.
	
	Fix $\lambda\in [24,\infty)$, define the {\it relativized entropy function} $\hh_\lambda:\R^+\to [0,\gamma]$ and the {\it Lyapunov exponent function} $\LLL_\lambda:\R^+\to [\log2,\infty)$ as 
	\begin{equation}\label{H-and-L}
		\hh_\lambda(t):=h_{\n_{\lambda,t}}(\sigma|S);\ \  \ \LLL_\lambda(t):=-(\Psi_\lambda)_\ast(\n_{\lambda,t}).
	\end{equation}
	By \eqref{relation-P-H-L}, we have
	\begin{equation}\label{P-H-L-relation}
		\PP_\lambda(t)=\hh_\lambda(t)-t\LLL_\lambda(t).
	\end{equation}
	Then the regularity of $ \PP_\lambda$ bowls down to that of $\hh_\lambda$ and $\LLL_\lambda$. Since the entropy functional  and the integration functional have certain minimal regularities,  one can expect that these two functionals  behave good when applying to $\n_{\lambda,t}$. We will see that it is indeed the case.

	\subsubsection{Some preliminary  facts}\label{sec-basic-facts}\
	
	At first, we study   the regularity of entropy function. By Corollary \ref{bounded-entropy}, $h_\mu(\sigma)\in [2\gamma,3\gamma]$ for any $\mu\in \M_{\Gg}(\Omega).$  We have
	
	\begin{lemma}\label{conti-entropy}
		The  entropy function $h_{\bullet }(\sigma):\M_{\Gg}(\Omega)\to [2\gamma,3\gamma]$ is upper semi-continuous (USC).
	\end{lemma}
	
	\begin{remark}
		{\rm
			When $X$ is a compact metric space and $T:X\to X$ is expansive, it is well-known that the entropy function $\mu\to h_\mu(T)$ is USC (see for example \cite[Corollary 9.2.17]{VO2016}). However in our case, the space $\Omega$ is not compact, so the result can not be applied.  We need to work it out by hand.
			
		}
	\end{remark}

	Next we study the regularity of the  map $(\Psi_\lambda)_\ast$. By \eqref{Psi-lambda-mu-upper},
	$$(\Psi_\lambda)_\ast(\mu)\le -\log2, \ \ \forall\ \mu\in \M(\Omega).$$

	\begin{lemma}\label{upper-semi-conti-Psi-ast}
		The map $(\Psi_\lambda)_\ast(\cdot):\M(\Omega)\to [-\infty,-\log2]$ is USC and affine.
	\end{lemma}

	\begin{remark}
		{\rm In general, we can not expect that $(\Psi_\lambda)_\ast(\cdot)$ is continuous since $\Omega$ is noncompact. }
	\end{remark}
	
	\begin{lemma}\label{conti-equilibrium}
		The function $\n_{\lambda,\cdot}:\R^+\to \M_\Gg(\Omega)$ defined by $t\to \n_{\lambda,t}$ is continuous.
	\end{lemma}
	
	All the lemmas in this subsection will be proven in Section \ref{sec-proof-continuity}.
	
	\subsubsection{The regularities of $\hh_\lambda, \LLL_\lambda$ and $\PP_\lambda$}\
	
	Now we have 
	
	\begin{proposition}\label{regularity-H-L}
		Fix $\lambda\geq24$. The following  hold:
		
		(1) $\LLL_\lambda$ is strictly  decreasing on $\R^+$ and $\LLL_\lambda(\R^+)\subset [\log 2,\gamma/d(\lambda)].$
		
		(2) Both $\hh_\lambda$ and $\LLL_\lambda$ are continuous on $\R^+.$
		
		(3) $\PP_\lambda\in C^1(\R^+)$ and $\PP_\lambda'(t)=-\LLL_\lambda(t)$.
		
		(4) $\hh_\lambda$ is strictly  decreasing on $\R^+$ with $\hh_\lambda(0)=\gamma$ and $\hh_\lambda(\R^+)\subset [0,\gamma].$
	\end{proposition}
	
	\begin{proof}
		(1) Fix $0\le s<t$. By  Theorem \ref{relative-variational-principle} and Proposition \ref{n-t-lambda}(5), we have
		\begin{align*}
			\PP_\lambda(s) & =h_{\n_{\lambda,s}}(\sigma|S)+s(\Psi_\lambda)_\ast(\n_{\lambda,s})=\hh_\lambda(s)-s\LLL_\lambda(s);\\
			\PP_\lambda(t) & >h_{\n_{\lambda,s}}(\sigma|S)+t(\Psi_\lambda)_\ast(\n_{\lambda,s})=\hh_\lambda(s)-t\LLL_\lambda(s).
		\end{align*}
		So we have
		\begin{align*}
			\PP_\lambda(t)-\PP_\lambda(s)  > (s-t)\LLL_\lambda(s).
		\end{align*}
		By using $\n_{\lambda,t}$ and the same argument, we get 
		\begin{equation*}
			\PP_\lambda(t)-\PP_\lambda(s)  <(s-t)\LLL_\lambda(t).
		\end{equation*}
		So we have
		\begin{equation}\label{derivative-P-lambda}
			\LLL_\lambda(t)<\frac{\PP_\lambda(t)-\PP_\lambda(s)}{s-t}<\LLL_\lambda(s).
		\end{equation}
		Then by Lemma \ref{upper-semi-conti-Psi-ast}, we conclude for any $t\in \R^+$,
		$$
		\log 2\le \LLL_\lambda(t)\le \LLL_\lambda(0).
		$$
		By Proposition \ref{measure-N}(2) and  Proposition \ref{n-t-lambda}(4), we have 
		$$d(\lambda)=\frac{\gamma}{-(\Psi_\lambda)_\ast(\n)}=
		\frac{\gamma}{-(\Psi_\lambda)_\ast(\n_{\lambda,0})}=\frac{\gamma}{\LLL_\lambda(0)}.$$
		So the result follows.
		
		(2) By Lemmas \ref{conti-entropy}, \ref{conti-equilibrium} and the fact that $\hh_\lambda(t)=h_{\n_{\lambda,t}}(\sigma)-\gamma$ (which is a consequence of Abramov-Rokhlin's formula), $\hh_\lambda$ is upper semi-continuous on $\R^+$.
		By Lemmas \ref{upper-semi-conti-Psi-ast} and \ref{conti-equilibrium}, $\LLL_\lambda$ is lower semi-continuous. By Corollary \ref{continuity-P-lambda}, $\PP_\lambda$ is continuous. So
		$\hh_\lambda(t)=\PP_\lambda(t)+t\LLL_\lambda(t)$ is also lower semi-continuous. Hence $\hh_\lambda$ is continuous on $\R^+.$
		
		For $t\in (0,\infty)$, we have
		$$
		\LLL_\lambda(t)=\frac{\hh_\lambda(t)-\PP_\lambda(t)}{t}.
		$$
		So $\LLL_\lambda$ is continuous on $(0,\infty).$
		Recall that $\LLL_\lambda$ is lower semi-continuous at $0$. On the other hand, $\LLL_\lambda$ is strictly decreasing on $\R^+$ by part (1), we have
		$$
		\limsup_{t\downarrow 0}\LLL_\lambda(t)\le \LLL_\lambda(0).
		$$
		So $\LLL_\lambda$ is also upper semi-continuous at $0$. Hence  $\LLL_\lambda$ is continuous at $0$.
		
		(3) Fix any $t\in \R^+.$ Since $\LLL_\lambda$ is continuous, let $s\to t$ in \eqref{derivative-P-lambda}, we conclude that $\PP_\lambda'(t)=-\LLL_\lambda(t).$
		
		(4) By Corollary \ref{bounded-entropy}, $\hh_\lambda(t)\in [0,\gamma]$. Fix $0\le s<t$. Then by parts (3), (1) and Lagrange's theorem, there exists $\tau\in (s,t)$ such that
		\begin{align*}
			& \hh_\lambda(s)-\hh_\lambda(t)  = \PP_\lambda(s)+s\LLL_\lambda(s)-\PP_\lambda(t)-t\LLL_\lambda(t)=
			\PP_\lambda'(\tau)(s-t)+s\LLL_\lambda(s)-t\LLL_\lambda(t)\\
			=& -\LLL_\lambda(\tau)(s-t)+s\LLL_\lambda(s)-t\LLL_\lambda(t)=s(\LLL_\lambda(s)-\LLL_\lambda(\tau))+
			t(\LLL_\lambda(\tau)-\LLL_\lambda(t))>0.
		\end{align*}
		By Corollary \ref{bounded-entropy}, $\hh_\lambda(0)=h_{\n}(\sigma|S)=\gamma.$
	\end{proof}
	
	\begin{remark}\label{H-L-infty}
		By $(1)$ and $(4)$, we can define 
		\begin{equation*}
			\hh_\lambda(\infty):=\lim_{t\to \infty}\hh_\lambda(t)\in [0,\gamma]\ \ \text{ and }\ \ \LLL_\lambda(\infty):=\lim_{t\to \infty}\LLL_\lambda(t)\in [\log2,\gamma/d(\lambda)].
		\end{equation*}
		Then both $\hh_\lambda$ and $\LLL_\lambda$ are continuous on $[0,\infty].$
	\end{remark}
	
	Now we can finish the proof of Theorem \ref{regularity-P-lambda}.
	
	\begin{proof}[Proof of Theorem \ref{regularity-P-lambda}]
		By Lemma \ref{regularity-P-lambda-CQ}, $\PP_\lambda: \R^+\to \R$ is strictly decreasing and 
		$$\PP_\lambda(0)=\gamma,\ \ \ \PP_\lambda(D(\lambda))=0.$$ So $\PP_\lambda(\R^+)\subset (-\infty,\gamma]$. By Proposition \ref{regularity-H-L}, $\PP_\lambda$ is $C^1$ on $\R^+$, $\PP_\lambda'(t)=-\LLL_\lambda(t)\le -\log 2$ and $\LLL_\lambda(t) $ is  strictly decreasing. Hence $\PP_\lambda$ is strictly convex and 
		\begin{equation*}
			\PP_\lambda'(0)=-\LLL_\lambda(0)=-\frac{\gamma}{d(\lambda)};  \ \ \  \PP_\lambda(t)\le \gamma-t\log 2.
		\end{equation*}
		Consequently $\PP_\lambda(\R^+)= (-\infty,\gamma]$ and $\PP_\lambda$ is a $C^1$-homeomorphism.
	\end{proof}

\subsection{Regularity of $\mathbf{L}_\lambda(\infty)$}\

	The following proposition further studies the properties of $L(\lambda,\infty)$, which can be linked to the transport exponent.
\begin{proposition}
	(1) For $\mathbf{G}$-a.e.\ $a$, we have
	\begin{equation*}
		\lim_{n\to\infty}\frac{\log|B^{a}_{n,\max}(\lambda)|}{n}=\mathbf{L}_{\lambda}(\infty),
	\end{equation*}
	where $|B^{a}_{n,\max}(\lambda)|=\max\{|B_{w}^{a}(\lambda)|:w\in\Omega^{a}_n\}$.
	
	(2) For each bounded interval $J\subset[24,\infty)$ there exists $C=C(J)>0$ such that for all $\lambda_1,\lambda_2\in J$,
	\begin{equation*}
		|\mathbf{L}_{\lambda_2}(\infty)-\mathbf{L}_{\lambda_1}(\infty)|\leq C|\lambda_1-\lambda_2|.
	\end{equation*}
\end{proposition}

\begin{proof}
	(1) By Lemmas \ref{iota-a} and \ref{number-Omega-a-n}, we have $\mathcal{Q}(a,\lambda,t,n)/t\geq|B_{n,\max}^{a}(\lambda)|$ and
	\begin{align*}
		\frac{1}{t}\mathcal{Q}(a,\lambda,t,n)
		&=\frac{1}{t}\log\sum_{w\in \Omega_{n}^{a}}|B_w^{a}(\lambda)|^t
		\leq\log\Big(\#\Omega^{a}_n\cdot |B_{n,\max}^{a}(\lambda)|^t\Big)\\
		&=\log\Big(\#\Omega^{1a}_{n+1}\cdot |B_{n,\max}^{a}(\lambda)|^t\Big)
		\leq \frac{1}{t}\log 10q_{n+1}(1a)+\log|B_{n,\max}^{a}(\lambda)|.
	\end{align*}
	Combining this with \eqref{q-n} gives
	\begin{align*}
		\log|B_{n,\max}^{a}(\lambda)|
		\leq\frac{1}{t}\mathcal{Q}(a,\lambda,t,n)
		\leq \frac{1}{t}\log20q_{n}(a)+\log|B_{n,\max}^{a}(\lambda)|.
	\end{align*}
	Since $q_n(a)$ grows subexponentially in $n$ for $\mathbf{G}$-a.e.\ $a$, dividing by $n$ and letting $n\to\infty$ yields
	\begin{align*}
		\liminf_{n\to\infty}\frac{\log|B_{n,\max}^{a}(\lambda)|}{n}
		\leq\frac{\mathbf{P}_{\lambda}(t)}{t}
		\leq\limsup_{n\to\infty}\frac{\log|B_{n,\max}^{a}(\lambda)|}{n}.
	\end{align*}
	Letting $t\to\infty$ and applying Theorem \ref{regularity-P-lambda}, we conclude that
	\begin{equation*}
		\lim_{n\to\infty}\frac{\log|B^{a}_{n,\max}(\lambda)|}{n}
		=\lim_{t\to\infty}\frac{\mathbf{P}_{\lambda}(t)}{t}
		=\mathbf{L}_{\lambda}(\infty)\in[\frac{\gamma}{d(\lambda)},-\log2].
	\end{equation*}
	
	(2) For any $t>0$ and $\lambda_1,\lambda_2\geq24$, \eqref{relation-P-H-L} and Corollary \ref{bounded-entropy} give
	\begin{align*}
		(\Psi_{\lambda_1})_\ast(\n_{\lambda_2,t})-(\Psi_{\lambda_1})_\ast(\n_{\lambda_1,t})
		&\leq\frac{h_{\n_{\lambda_1,t}}(\sigma|S)-h_{\n_{\lambda_2,t}}(\sigma|S)}{t}
		\leq\frac{2\gamma}{t}.
	\end{align*}
	Hence
	\begin{align}\label{L-infty-1}
		&(\Psi_{\lambda_2})_\ast(\n_{\lambda_2,t})-(\Psi_{\lambda_1})_\ast(\n_{\lambda_1,t})\notag\\
		&\leq(\Psi_{\lambda_1}-\Psi_{\lambda_2})_\ast(\n_{\lambda_2,t})+\frac{2\gamma}{t}
		=\lim_{n\to\infty}\frac{1}{n}\int\left(\psi_{\lambda_1,n}-\psi_{\lambda_2,n}\right)d\n_{\lambda_2,t}+\frac{2\gamma}{t}.
	\end{align}
	Following the proof of \cite[Proposition 4.17]{CQ2025} (which establishes the local Lipschitz property of $\mathbf{L}_{\lambda}(0)$), there exists an absolute constant $C>1$ such that
	\begin{align}\label{L-infty-2}
		\lim_{n\to\infty}\int\left(\psi_{\lambda_1,n}-\psi_{\lambda_2,n}\right)d\n_{\lambda_2,t}
		\leq C\lambda_2\theta|\lambda_1-\lambda_2|,
		\quad\text{where}\quad \theta=\int \vartheta\,d_{\lambda_2,t}.
	\end{align}
	By Lemma \ref{Psi-and-vartheta}, we have
	\begin{align}\label{L-infty-3}
		\theta\cdot\log(\lambda_2/5)\leq-(\Psi_{\lambda_2})_\ast(\n_{\lambda_2,t})=\mathbf{L}_{\lambda_2}(t).
	\end{align}
	Combining \eqref{L-infty-1}--\eqref{L-infty-3} yields
	\begin{align*}
		|\mathbf{L}_{\lambda_2}(t)-\mathbf{L}_{\lambda_1}(t)|
		&\leq \frac{C_3\lambda_2\,|\mathbf{L}_{\lambda_2}(t)|}{\log(\lambda_2/5)}|\lambda_1-\lambda_2|+\frac{2\gamma}{t}\leq\frac{2\gamma}{t}+\frac{C_3\lambda_2\max\{\log2,\gamma/d(\lambda_2)\}}{\log(\lambda_2/5)}|\lambda_1-\lambda_2|.
	\end{align*}
	Letting $t\to\infty$ and using the continuity of $t\mapsto\mathbf{L}_{\lambda}(t)$ (Theorem \ref{regularity-P-lambda}), we obtain
	\begin{align*}
		|\mathbf{L}_{\lambda_2}(\infty)-\mathbf{L}_{\lambda_1}(\infty)|
		&\leq\frac{C_3\lambda_2\max\{\log2,\gamma/d(\lambda_2)\}}{\log(\lambda_2/5)}|\lambda_1-\lambda_2|.
	\end{align*}
	This completes the proof.
\end{proof}
	\section{Proof of technical Lemmas}\label{sec-technical-lemma}
	
	\subsection{Proof of Lemma \ref{a-a-Q-lambda-t}}\label{sec-proof-a-a-Q-lambda-t}\

	\subsubsection{Two auxiliary lemmas}\
	
	We start with some notations. For any $t\in \R,\lambda\ge24, n\in \N, a\in \N^\N, \tT\in \mathscr T,$ define 
	\begin{equation}\label{tilde-P}
		\begin{cases}
			\ \ \  \p(a,\lambda,t,n)&:=\sum_{w\in \Omega_{a,n}}e^{t\psi_{\lambda,n}(w)}\\
			\p(a,\lambda,t,n;\tT)&:=\sum_{w\in \Omega_{a,n}(\tT)}e^{t\psi_{\lambda,n}(w)}\\
			\p(\tT;a,\lambda,t,n)&:=\sum_{w\in \Xi(\tT,a|_n)}e^{t\psi_{\lambda,n}(w)}.
		\end{cases}
	\end{equation}
	We use the following convention
	\begin{equation*}\label{convention-P}
		\p(\tT;a,\lambda,t,0):=1,\ \ \forall\ \tT\in \T.
	\end{equation*}
	By \eqref{Q-t-lambda}, we have 
	\begin{equation}\label{relation-P-Q}
		\p(a,\lambda,t,n)=\exp(q_{t,\lambda,n}(a)).
	\end{equation}

	We have the following:
	
	\begin{lemma}\label{P-estimate-1}
		For any $a\in\N^{\N}, \lambda\geq24, t\ge 0$ and  $n\in\N$,   we have
		\begin{align*}
			\begin{cases}
				\mathscr P(a,\lambda,t,n;\mathbf{1})\sim\mathscr P(a,\lambda,t,n), & \\
				\mathscr P(a,\lambda,t,n;\mathbf{3})\sim\mathscr P(a,\lambda,t,n),& \text{ if }\ \  a_n>1,\\
				\mathscr P(a,\lambda,t,n;\mathbf{2})\sim\mathscr P(a,\lambda,t,n),&  \text{ if }\ \  a_n=1.
			\end{cases}
		\end{align*}
	\end{lemma}

	We also have the following counterpart of \cite[Lemma 4.6]{CQ2025}:

		\begin{lemma}\label{P-estimate-2}
			For any $a\in\N^{\N}, \lambda\geq24, t\ge 0$ and  $n\in\N$, we have 
			\begin{align*}
				\p(\one;a,\lambda,t,n)+\p(\two;a,\lambda,t,n)=\p(a,\lambda,t,n)\sim\p(\one;a,\lambda,t,n)+\p(\three;a,\lambda,t,n).
			\end{align*}
	\end{lemma}

    We will prove these two lemmas in Section \ref{sec-proof-Lemma-4.1-4.2}.
	
	\subsubsection{Proof of Lemma \ref{a-a-Q-lambda-t}}\
	
	\begin{proof}
		By \eqref{Q-t-lambda} and \eqref{def-Omega_a,n}, if $a|_n=b|_n$, then $q_{\lambda,t,n}(a)=q_{\lambda,t,n}(b)$. So $Q_{\lambda,t}$ has bounded variation with $C_{bv}(Q_{\lambda,t})=0.$
		
		 To show  $Q_{\lambda,t}\in \mathcal F(\N^\N)$, it is sufficient to prove that $Q_{\lambda,t}$ is almost additive. By \eqref{relation-P-Q}, it is equivalent to prove that 
			$$ \p(a,\lambda,t,n+m) \sim\p(a,\lambda,t,n)\p(S^na,\lambda,t,m).$$
			By \eqref{def-Xi-N}, Remark \ref{psi-w} (ii) and \eqref{tilde-P}, we have 
			\begin{align*}
				\p(a,\lambda,t,n+m) & =\sum_{w\in \Omega_{a,n+m}}e^{t\psi_{\lambda,n+m}(w)}=\sum_{u\in \Omega_{a,n}}\sum_{v\in \Xi(\tT_u,S^na|_m)}e^{t\psi_{\lambda,n+m}(uv)}\\
				&=\sum_{\tT\in \T}\sum_{u\in \Omega_{a,n}(\tT)}\sum_{v\in \Xi(\tT,S^na|_m)}e^{t\psi_{\lambda,n+m}(uv)}\\
				&\sim\sum_{\tT\in \T}\sum_{u\in \Omega_{a,n}(\tT)}e^{t\psi_{\lambda,n}(u)}\sum_{v\in \Xi(\tT,S^na|_m)}e^{t\psi_{\lambda,m}(v)}\\
				&=\sum_{\tT\in \T} \p(a,\lambda,t,n;\tT)\p(\tT;S^na,\lambda,t,m)\\
                &\leq3\p(a,\lambda,t,n)\p(S^na,\lambda,t,m).
			\end{align*}
            
			In the following, we only need  to prove that 
            $$\p(a,\lambda,t,n+m)\gtrsim\p(a,\lambda,t,n)\p(S^na,\lambda,t,m).$$ 
			
			 We discuss two cases:
			
			{\rm Case 1:}  $a_n=1$. By Lemmas \ref{P-estimate-1} and \ref{P-estimate-2}, we have  
			\begin{align*}
				\sum_{\tT\in \{\one,\two\}} \p(a,\lambda,t,n;\tT)\p(\tT;S^na,\lambda,t,m)&\sim \p(a,\lambda,t,n)\sum_{\tT\in \{\one,\two\}}\p(\tT;S^na,\lambda,t,m)\\
				&=\p(a,\lambda,t,n)\p(S^na,\lambda,t,m).
			\end{align*}
			
			{\rm Case 2:} $a_n>1$. By Lemmas \ref{P-estimate-1} and \ref{P-estimate-2},  we have 
			\begin{align*}
				\sum_{\tT\in \{\one,\three\}} \p(a,\lambda,t,n;\tT)\p(\tT;S^na,\lambda,t,m)&\sim \p(a,\lambda,t,n)\sum_{\tT\in \{\one,\three\}}\p(\tT;S^na,\lambda,t,m)\\
				&\sim \p(a,\lambda,t,n)\p(S^na,\lambda,t,m).
			\end{align*} 
			As a result, we always have 
			\begin{equation*}
				\p(a,\lambda,t,n+m)\sim\sum_{\tT\in\T} \p(a,\lambda,t,n;\tT)\p(\tT;S^na,\lambda,t,m)\gtrsim \p(a,\lambda,t,n)\p(S^na,\lambda,t,m).
			\end{equation*}
			So we conclude that	$Q_{\lambda,t}$ is almost additive.
			
			By Lemma \ref{Psi-aa}, $\psi_{\lambda,1}(x)\le0$ for any $x\in \Omega.$ By equation \eqref{Q-t-lambda}, for any $t\ge0$, we have
			$$q_{\lambda,t,1}(a)=\log\sum_{w\in \Omega_{a,1}}e^{t\psi_{\lambda,1}(w)} \le \log\#\Omega_{a,1}=\log (2a_1+2).$$
			By Lemma \ref{q-n} (2),	we have $\Gg([k])\sim k^{-2}$ and hence
			\begin{equation*}
				\int_{\N^\N}q_{\lambda,t,1}^+(a)d\Gg(a)\le \sum_{k=1}^\infty \log(2k+2)\Gg([k])<\infty.
			\end{equation*}
			That is, $q_{\lambda,t,1}^+\in L^1(\Gg)$.
	\end{proof}

	\subsubsection{Proof of Lemmas \ref{P-estimate-1} and \ref{P-estimate-2}}\label{sec-proof-Lemma-4.1-4.2}\

	Lemma \ref{P-estimate-1} is a direct consequence of \cite[Proposition 9.2]{LQW2014}.
	
	\begin{proof}[Proof of Lemma \ref{P-estimate-1}]
		By \eqref{tilde-P}, \eqref{relation-P-Q}, Lemma \ref{relation-two-Q} and \eqref{def-Q},
		we have 
		\begin{equation*}
			\p(a,\lambda,t,n)=\sum_{w\in \Omega_{n+1}^{\check a}}|B^{\check a}_{w}(\lambda)|^t \ \ \text{ and }\ \ 
			\p(a,\lambda,t,n;\tT)=\sum_{w\in \Omega_{n+1}^{\check a}(\tT)}|B^{\check a}_{w}(\lambda)|^t.
		\end{equation*}
		
		For $m\in \N$ and $t\ge0$ define
		\begin{equation*}
			A_{m,t}:=\sum_{j=1}^{m}\frac{1}{(m+1)^t}\sin^{2t}\frac{j\pi}{m+1}.
		\end{equation*}
		Fix any $a\in \N^\N$ such that $a_1=m$. Define
		$$
		\zeta_m:=\frac{|B^a_{\one e}(\lambda)|}{|B^a_{\one}(\lambda)|}, \ \ \text{ where } \ \ e=(\two,1)_m.
		$$
		Then by \cite[Proposition 9.2]{LQW2014} (take $\varepsilon=0$ in that proposition), we have
		\begin{equation*}
			\frac{\mathscr P(a,\lambda,t,n;\mathbf{1})}{\mathscr P(a,\lambda,t,n)}\sim 1;\ \  \frac{\mathscr P(a,\lambda,t,n;\mathbf{2})}{\mathscr P(a,\lambda,t,n)}\sim \frac{\zeta_{a_n}^t}{A_{a_n,t}};\ \ \frac{\mathscr P(a,\lambda,t,n;\mathbf{3})}{\mathscr P(a,\lambda,t,n)}\sim 1, (\text{ if } a_n>1).
		\end{equation*}
		So the first and the second statement  holds. Now assume $a_n=1$. Then  $\zeta_1=1$ (see \cite{LQW2014} proof of Corollary 3.4) and $A_{1,t}=2^{-t}$.
		So the third statement holds.
	\end{proof}
	
	\begin{remark}
		{\rm We note that, in \cite[Proposition 9.2]{LQW2014}, only $t\in (0,1)$ was considered. However by checking the proof, the result indeed holds for all $t\in \R^+.$
		}
	\end{remark}

	To prove Lemma \ref{P-estimate-2}, we need the following 
	
	\begin{lemma}\label{band-length-to-psi}
		For any $\lambda\ge24,$ there exists a constant $\xi=\xi(\lambda)>1$ such that for any $a\in \N^\N,$ $n\in \N$ and  $w\in \Omega_{a,n}$ with $w_n=(\tT,l)_{a_n}$,
		\begin{equation*}
			\begin{cases}
				\left|\psi_{\lambda,n-1}(w|_{n-1})-\psi_{\lambda,n}(w)-\log a_n+2\log \sin \frac{l\pi}{a_n+2}\right|\le\log \xi+\log3, & \mbox{if } \tT\ne \two, \\
				\left|\psi_{\lambda,n-1}(w|_{n-1})-\psi_{\lambda,n}(w)-a_n\log \lambda\right|\le a_n\log 5+\log \xi, & \mbox{if } \tT=\two.
			\end{cases}
		\end{equation*}
	\end{lemma}
	
	\begin{proof}[Proof of Lemma \ref{P-estimate-2}]
		By \eqref{tilde-P} and \eqref{subset-Xi-Omega-n}, we have 
		\begin{align}
			\label{relation-P-and-P-t}		&\p(a,\lambda,t,n)=\p(\one;a,\lambda,t,n)+\p(\two;a,\lambda,t,n);\\
			\label{P-two-P-three}&\p(\three;a,\lambda,t,n)\le\p(\two;a,\lambda,t,n).
		\end{align}
		
		\noindent {\bf Claim:} If $a_1>1$, then $\p(\three;a,\lambda,t,n)\sim\p(\two;a,\lambda,t,n)$.
		
		\noindent $\lhd$
		Assume $a_1>1$. By the admissible rule \eqref{admissible-T-A}, \eqref{admissible-A-A} and  the almost-additivity of $\Psi_\lambda,$
		\begin{align}
			& \p(\three;a,\lambda,t,n)
			=\sum_{w\in \Xi(\three,a|_n)}e^{t\psi_{\lambda,n}(w)}\notag\\
			=&\sum_{j=1}^{a_1}\sum_{u\in \Xi(\one,Sa|_{n-1})}e^{t\psi_{\lambda,n}((\one,j)_{a_1}u)}+
			\sum_{j=1}^{a_1-1}\sum_{v\in \Xi(\three,Sa|_{n-1})}e^{t\psi_{\lambda,n}((\three,j)_{a_1}v)}\notag\\
			\sim& \sum_{j=1}^{a_1}e^{t\psi_{\lambda,1}((\one,j)_{a_1})}\sum_{u\in \Xi(\one,Sa|_{n-1})}e^{t\psi_{\lambda,n-1}(u)}+\sum_{j=1}^{a_1-1}
			e^{t\psi_{\lambda,1}((\three,j)_{a_1})}\sum_{v\in \Xi(\three,Sa|_{n-1})}e^{t\psi_{\lambda,n-1}(v)}\notag\\
			\label{P-3-sim} =& \p(\one;Sa,\lambda,t,n-1) \sum_{j=1}^{a_1}e^{t\psi_{\lambda,1}((\one,j)_{a_1})}+\p(\three;Sa,\lambda,t,n-1)\sum_{j=1}^{a_1-1}
			e^{t\psi_{\lambda,1}((\three,j)_{a_1})}.
		\end{align}
		By the same computation, we have 
		\begin{align}
			& \p(\two;a,\lambda,t,n)\notag\\
			\label{P-2-sim} \sim &\p(\one;Sa,\lambda,t,n-1) \sum_{j=1}^{a_1+1}e^{t\psi_{\lambda,1}((\one,j)_{a_1})}+\p(\three;Sa,\lambda,t,n-1)\sum_{j=1}^{a_1}
			e^{t\psi_{\lambda,1}((\three,j)_{a_1})}.
		\end{align}
		Combine with \eqref{P-two-P-three}, it is sufficient to show that 
		\begin{equation}\label{suffice}
			e^{\psi_{\lambda,1}((\one,a_1+1)_{a_1})}\sim e^{\psi_{\lambda,1}((\one,a_1)_{a_1})} \ \ \ \text{ and } \ \ \ e^{\psi_{\lambda,1}((\three,a_1)_{a_1})}\sim e^{\psi_{\lambda,1}((\three,a_1-1)_{a_1})}.
		\end{equation}
		
		Write $e:=(\one,a_1+1)_{a_1},\hat e:=(\one,a_1)_{a_1}$. By Lemma \ref{band-length-to-psi}, we have
		\begin{align*}
			& \left|\psi_{\lambda,0}(e|_0)-\psi_{\lambda,1}(e)-\log a_1+2\log\sin\frac{(a_1+1)\pi}{a_1+2}\right|\lesssim_\lambda 1,\\
			& \left|\psi_{\lambda,0}(\hat e|_0)-\psi_{\lambda,1}(\hat e)-\log a_1+2\log\sin\frac{a_1\pi}{a_1+2}\right|\lesssim_\lambda 1.
		\end{align*} 
		By Remark \ref{psi-w} (iii), $\psi_{\lambda,0}(e|_0)=\psi_{\lambda,0}(\hat e|_0).$ So 
		\begin{equation*}
			|\psi_{\lambda,1}(e)-\psi_{\lambda,1}(\hat e)|\lesssim_\lambda \left|\log\sin\frac{(a_1+1)\pi}{a_1+2}-\log\sin\frac{a_1\pi}{a_1+2}\right|+1\sim 1.
		\end{equation*}
		Hence the first   of \eqref{suffice} holds. 
		
		The same argument shows that the second statement of \eqref{suffice} holds.
		\hfill $\rhd$

		 We discuss two cases:
			
			{\rm Case 1:} $a_1>1$. The lemma  follows directly from \eqref{relation-P-and-P-t}, \eqref{P-two-P-three} and Claim.
			
			{\rm Case 2:} $a_1=1$. By the almost-additivity of $\Psi_\lambda$ and Corollary \ref{esti-psi-lambda-1}, we have 
			\begin{align}
				&\p(\one;a,\lambda,t,n)=\sum_{w\in \Xi(\one,a|_n)}e^{t\psi_{\lambda,n}(w)}= \sum_{u\in \Xi(\two,Sa|_{n-1})}e^{t\psi_{\lambda,n}((\two,1)_1u)}\notag\\
				\label{P-1-sim} \sim &e^{t\psi_{\lambda,1}((\two,1)_1)}\sum_{u\in \Xi(\two,Sa|_{n-1})}e^{t\psi_{\lambda,n-1}(u)}
				\sim\p(\two;Sa,\lambda,t,n-1).
			\end{align}
			By  \eqref{P-1-sim}, \eqref{P-3-sim}, Corollary \ref{esti-psi-lambda-1} and  \eqref{relation-P-and-P-t},
			\begin{align*}
				&\p(\one;a,\lambda,t,n)+\p(\three;a,\lambda,t,n)\\
				\sim &\p(\two;Sa,\lambda,t,n-1)+\p(\one;Sa,\lambda,t,n-1)=\p(Sa,\lambda,t,n-1).
			\end{align*}
			On the other hand, by \eqref{relation-P-and-P-t}, \eqref{P-1-sim}, \eqref{P-2-sim}, Corollary \ref{esti-psi-lambda-1} and \eqref{P-two-P-three},
			\begin{align*}
				\p(a,\lambda,t,n) &=\p(\one;a,\lambda,t,n)+\p(\two;a,\lambda,t,n)\\
				&\sim \p(\two;Sa,\lambda,t,n-1)+[\p(\one;Sa,\lambda,t,n-1)+\p(\three;Sa,\lambda,t,n-1)]\\
				&\sim\p(\two;Sa,\lambda,t,n-1)+\p(\one;Sa,\lambda,t,n-1)=\p(Sa,\lambda,t,n-1).
			\end{align*}
			So the result follows.
		%
	\end{proof}

	\subsubsection{Proof of Lemma \ref{band-length-to-psi}}\

	We need the following lemma, which is a direct consequence of \cite[Lemma 3.6 and Corollary 3.2]{LQW2014}:
	\begin{lemma}[\cite{LQW2014}]\label{band-compare}
		Assume $a\in\N^\N$ and $\lambda\geq24$. Assume $w\in\Omega^a_{n}$ and $e=(\mathbf{t},l)_{a_{n+1}}$ with $w\to e$.  Then there exists constant $\xi=\xi(\lambda)>1$ such that if $\mathbf{t}\neq\mathbf{2}$, then
		\begin{equation}\label{compare-1}
			\xi^{-1}(a_{n+1}+2)\csc^2\frac{l\pi}{a_{n+1}+2}\le \frac{|B^a_{w}(\lambda)|}{|B^a_{we}(\lambda)|}\leq
			\xi(a_{n+1}+2)\csc^2\frac{l\pi}{a_{n+1}+2}.
		\end{equation}
		If  $e=(\mathbf{2},1)_{a_{n+1}}$, then
		\begin{equation}\label{compare-2} 
			\xi^{-1}(\lambda/5)^{a_{n+1}}\le\frac{|B^a_{w}(\lambda)|}{|B^a_{we}(\lambda)|}\le \xi(5\lambda)^{a_{n+1}}.
		\end{equation}
	\end{lemma}
\begin{remark}
{\rm
The original formulation of \eqref{compare-1} in \cite{LQW2014} is: 
$$\xi^{-1}(p+1)\csc^2\frac{l\pi}{p+1}\le \frac{|B^a_{w}(\lambda)|}{|B^a_{we}(\lambda)|}\leq
			\xi(p+1)\csc^2\frac{l\pi}{p+1}.$$
The definition of $p$ can be found in \cite[Page 294]{LQW2014}. Note that here $1\le l\leq p$ and $a_{n+1}\leq p+1\leq a_{n+1}+2$. Therefore, after a simple calculation we can state it as the present form with $\xi$ replaced by $2\xi$.
}
\end{remark}
	
	Lemma \ref{band-length-to-psi} is a direct consequence of Lemma \ref{band-compare}.
	
	\begin{proof}[Proof of Lemma \ref{band-length-to-psi}]
		Write $\hat w:=w|_{n-1}$. By \eqref{def-Psi-w} and \eqref{Def-iota-w}, we have 
		\begin{equation*}
			\psi_{\lambda,n-1}(\hat w)=\log|B^{1a}_{\theta \hat w}(\lambda)|\ \ \ \text{ and }\ \ \ \psi_{\lambda,n}(w)=\log|B^{1a}_{\theta \hat w w_n}(\lambda)|,
		\end{equation*}  
		where $\theta=\one(\two,1)_1$ or $\three(\one,1)_1$. If $\mathbf t\ne \two$, then by \eqref{compare-1}, the first estimate holds. If $\mathbf t= \two$, then by \eqref{compare-2}, the second estimate holds.
	\end{proof}
	
	\subsection{Proof of Lemmas in Section \ref{sec-basic-facts}}\label{sec-proof-continuity}\
	
	\begin{proof}[Proof of Lemma \ref{conti-entropy}]
		Recall that $\xi$ defined in \eqref{generator} is a generator for $\sigma$. So for any $\nu\in \M_\Gg(\Omega)$, we have
		\begin{equation*}
			h_\nu(\sigma)=h_\nu(\sigma,\xi), \ \ \ \text{ and }\ \  h_\nu(\sigma,\xi)=
			\lim_{n\to\infty}\frac{H_\nu(\xi^n)}{n}=\inf_{n}\frac{H_\nu(\xi^n)}{n}.
		\end{equation*}
		Write $\phi(x):=-x\log x$. It is seen that $\phi$ is continuous, concave  and positive on $[0,1]$.
		By the definition, we have
		\begin{align*}
			H_\nu(\xi^n) & =\sum_{w\in \Omega_n}\phi(\nu([w]))=\sum_{\vec a\in \N^n}\sum_{w\in \Omega_{\vec a, n}}\phi(\nu([w])).
		\end{align*}
		For any $M\in \N$, write $\mathcal A_M=\{1,\cdots,M\}$, and define
		\begin{align*}
			H_{\nu,M}(\xi^n) & =\sum_{\vec a\in \mathcal A_M^n}\sum_{w\in \Omega_{\vec a, n}}\phi(\nu([w])).
		\end{align*}
		Notice that the above summation is a finite summation.
		
		\noindent {\bf Claim:} The following uniform estimate holds:
		\begin{equation*}
			0\le H_{\nu}(\xi^n)-H_{\nu,M}(\xi^n)\lesssim n\left(\frac{n}{M}+\delta(M)\right), \ \ \text{where }\ \ \delta(M)=\int_{M}^{\infty}\frac{\log x dx}{x^2}.
		\end{equation*}
		
		\noindent $\lhd$
		Since $\phi$ is positive, the first inequality holds trivially.
		
		Fix any $\vec a\in \N^n$. Since $\nu\in\mathcal{M}_\Gg(\Omega),$  by Jensen's inequality and Lemma \ref{number-Omega-a-n}, we have
		\begin{align*}
			\sum_{w\in \Omega_{\vec a, n}}\phi(\nu([w])) & =\#\Omega_{\vec a,n}\sum_{w\in \Omega_{\vec a, n}}\frac{\phi(\nu([w]))}{\#\Omega_{\vec a,n}}\le\#\Omega_{\vec a,n}\cdot\phi\left(\sum_{w\in \Omega_{\vec a, n}}\ \frac{\nu([w])}{\#\Omega_{\vec a,n}}\right)\\
			&=\#\Omega_{\vec a,n}\cdot\phi\left( \frac{\Gg([\vec a])}{\#\Omega_{\vec a,n}}\right)= -\Gg([\vec a])(\log\Gg([\vec a])-\log  \#\Omega_{\vec a,n})\\
			&\lesssim \Gg([\vec a])(\log q_n(\vec a)+1)\lesssim \Gg([\vec a])\log q_n(\vec a).
		\end{align*}
		Hence we have
		\begin{align}
			\nonumber 0&\le  H_{\nu}(\xi^n)-H_{\nu,M}(\xi^n)=\sum_{\vec a\in \N^n\setminus \mathcal A_M^n}\sum_{w\in \Omega_{\vec a, n}}\phi(\nu([w]))\le \sum_{i=1}^{n}\sum_{\vec a\in \N^n, a_i\ge M+1} \sum_{w\in \Omega_{\vec a, n}}\phi(\nu([w]))\\
			\label{entropy-control}  &\lesssim\sum_{i=1}^{n}\sum_{\vec a\in \N^n, a_i\ge M+1} \Gg([\vec a])\log q_n(\vec a).
		\end{align}
		Now fix $i\in \{1,\cdots,n\}$. For $\vec a\in \N^n$, write $\vec b=a_1\cdots a_{i-1}, \vec c=a_{i+1}\cdots a_n$, then $\vec a=\vec b a_i\vec c.$ We have
		\begin{equation*}
			q_n(\vec a)\sim q_{i-1}(\vec b) a_i q_{n-i}(\vec c)  \ \text{ and }\ \Gg([\vec a])\sim \frac{1}{q_n^2(\vec a)}\sim \frac{1}{q_{i-1}^2(\vec b)a_i^2 q_{n-i}^2(\vec c) }\sim \frac{\Gg([\vec b])\Gg([\vec c])}{a_i^2}.
		\end{equation*}
		Consequently,  we have
		\begin{align*}
			& \sum_{\vec a\in \N^n, a_i\ge M+1}\Gg([\vec a])\log q_n(\vec a)\\
			\sim & \sum_{a_i\ge M+1}\sum_{\vec b\in \N^{i-1}}\sum_{\vec c\in \N^{n-i}}\frac{\Gg([\vec b])\Gg([\vec c])}{a_i^2}(\log q_{i-1}(\vec b)+\log a_i+\log q_{n-i}(\vec c))\\
			=&\sum_{a_i\ge M+1}\frac{1}{a_i^2}\sum_{\vec b\in \N^{i-1}} \Gg([\vec b])\log q_{i-1}(\vec b)\sum_{\vec c\in \N^{n-i}}\Gg([\vec c])+\\
			& \sum_{a_i\ge M+1}\frac{\log a_i}{a_i^2}\sum_{\vec b\in \N^{i-1}} \Gg([\vec b])\sum_{\vec c\in \N^{n-i}}\Gg([\vec c])+\\
			& \sum_{a_i\ge M+1}\frac{1}{a_i^2}\sum_{\vec b\in \N^{i-1}} \Gg([\vec b])\sum_{\vec c\in \N^{n-i}}\Gg([\vec c])\log q_{n-i}(\vec c)\\
			\sim&\frac{1}{M}\int_{\N^\N}\log q_{i-1}(a)d\Gg(a)+\int_{M}^{\infty}\frac{\log x dx}{x^2}+\frac{1}{M}\int_{\N^\N}\log q_{n-i}(a)d\Gg(a)\\
			\sim &\frac{(i-1)\gamma }{M}+\delta(M)+\frac{(n-i)\gamma}{M}\sim \frac{n}{M}+\delta(M).
		\end{align*}
		Now combining with \eqref{entropy-control}, the claim holds.
		\hfill $\rhd$
		
		Now assume  $\mu_k,\mu\in \M_\Gg(\Omega)$ and $\mu_k\rightharpoonup \mu$.
		By the  Claim, there exists an absolute constant $C>0$ such that for any $k,n,M\in \N$,
		\begin{align*}
			& h_{\mu_k}(\sigma) =\inf_{n\in \N} \frac{H_{\mu_k}(\xi^n)}{n}\le \frac{H_{\mu_k}(\xi^n)}{n}\\
			=&\frac{H_{\mu_k}(\xi^n)-H_{\mu_k,M}(\xi^n)}{n}+
			\frac{H_{\mu_k,M}(\xi^n)-H_{\mu,M}(\xi^n)}{n}+\frac{H_{\mu,M}(\xi^n)-H_{\mu}(\xi^n)}{n}+
			\frac{H_{\mu}(\xi^n)}{n}\\
			\le&C\left(\frac{n}{M}+\delta(M)\right)+
			\frac{H_{\mu_k,M}(\xi^n)-H_{\mu,M}(\xi^n)}{n}+
			\frac{H_{\mu}(\xi^n)}{n}.
		\end{align*}
		Fix any $\varepsilon>0$ and $n\in \N,$ choose $M$ large enough such that $C(\frac{n}{M}+\delta(M))<\varepsilon.$ Since $[w]$ is open and closed for any $w\in \Omega_\ast$, we have $\mu_k([w])\to \mu([w])$ as $k\to \infty$. So
		\begin{align*}
			\limsup_{k\to\infty} h_{\mu_k}(\sigma)  & \le \varepsilon+\lim_{k\to\infty}\frac{H_{\mu_k,M}(\xi^n)-H_{\mu,M}(\xi^n)}{n}+\frac{H_{\mu}(\xi^n)}{n}
			=\varepsilon+\frac{H_{\mu}(\xi^n)}{n}.
		\end{align*}
		Hence we have
		$$\limsup_{k\to\infty} h_{\mu_k}(\sigma) \le \varepsilon+\inf_{n}\frac{H_{\mu}(\xi^n)}{n}=\varepsilon+h_{\mu}(\sigma) .$$
		Consequently, the entropy function $h_{\bullet}(\sigma)$ is upper semi-continuous on $\mathcal{M}_\Gg(\Omega).$
	\end{proof}
	
	\begin{proof}[Proof of Lemma \ref{upper-semi-conti-Psi-ast}]
		Recall that $\M(\Omega)$ is a Polish space. Assume $\mu_n,\mu\in \M(\Omega)$ and $\mu_n\rightharpoonup \mu$. Write $C:=C_{aa}(\Psi_\lambda)$.
		
		\noindent {\bf Claim:} For any $k\in \N$,
		\begin{equation*}
			\limsup_{n\to\infty} (\Psi_\lambda)_\ast(\mu_n)\le \int_{\Omega}
			\frac{\psi_{\lambda,k}+C}{k}d\mu.
		\end{equation*}
		
		\noindent $\lhd$
		Let $k\in \N$ be fixed. For any  $ K\in\N$, define
		$$
		\Omega(K):=\{x\in \Omega: \Pi(x)|_k\in \{1,\cdots,K\}^k\}.
		$$
		Then $\Omega(K)\uparrow \Omega$ as $K\uparrow \infty$. Define
		$$\hat \psi_K:=\psi_{\lambda,k}\chi_{\Omega(K)}.$$
		Since $\psi_{\lambda,k}\le 0$,
		we have $\hat\psi_K\downarrow \psi_{\lambda,k}$ as $K\to\infty.$ Notice that $\Omega(K)$ is a finite union of cylinders, hence it is both open and closed. Consequently, $\chi_{\Omega(K)}$ is continuous. By \eqref{main-esti-psi}, $\hat\psi_K\in C_b(\Omega)$. Since $\mu_n\rightharpoonup\mu$, by \eqref{Psi-lambda-mu-upper}, we have
		\begin{align*}
			\limsup_{n\to\infty}(\Psi_\lambda)_\ast(\mu_n) & =\limsup_{n\to\infty}\inf_{m}\int_{\Omega}
			\frac{\psi_{\lambda,m}+C}{m}d\mu_n\le\limsup_{n\to\infty}\int_{\Omega}
			\frac{\psi_{\lambda,k}+C}{k}d\mu_n\\
			&\le \limsup_{n\to\infty}\int_{\Omega}
			\frac{\hat\psi_K+C}{k}d\mu_n=\int_{\Omega}\frac{\hat\psi_K+C}{k}d\mu.
		\end{align*}
		Now by the monotone convergence theorem, we have
		$$
		\lim_{K\to\infty}\int_{\Omega}\frac{\hat\psi_K+C}{k}d\mu=
		\int_{\Omega}\frac{\psi_{\lambda,k}+C}{k}d\mu.
		$$
		So the claim holds.
		\hfill $\rhd$
		
		By  the Claim and \eqref{Psi-lambda-mu-upper}, $(\Psi_\lambda)_\ast(\cdot)$ is upper semi-continuous.
		
		The affine property of $(\Psi_\lambda)_\ast(\cdot)$ follows from the definition.
	\end{proof}
	
	\begin{proof}[Proof of Lemma \ref{conti-equilibrium}]
		Assume $t_n,t\in \R^+$ and $t_n\to t$. It is enough to show that: for any subsequence $\{n_k:k\in \N\}$ one can find a further subsequence $\{n_{k_l}:l\in \N\}$ such that $\n_{\lambda,t_{n_{k_l}}}\rightharpoonup \n_{\lambda,t}$.
		
		By Lemma \ref{compact-M-G-Omega}, $\M_\Gg(\Omega)$ is compact. Since  $\{\n_{\lambda,t_{n_k}}\}\subset \M_\Gg(\Omega)$, there exist a subsequence $\{n_{k_l}:l\in \N\}$ and $\mu\in \M_\Gg(\Omega)$ such that $\n_{\lambda,t_{n_{k_l}}}\rightharpoonup \mu$. Now we show that $\mu=\n_{\lambda,t}$. Since $t\in \R^+$, by Lemmas \ref{conti-entropy} and \ref{upper-semi-conti-Psi-ast}, Theorem \ref{relative-variational-principle} and  Corollary \ref{continuity-P-lambda},
		\begin{align*}
			h_\mu(\sigma)+t(\Psi_\lambda)_\ast(\mu)\ge& \limsup_{l\to\infty} h_{\n_{\lambda,t_{n_{k_l}}}}(\sigma)+t\limsup_{l\to\infty} (\Psi_\lambda)_\ast(\n_{\lambda,t_{n_{k_l}}})\\
			\ge& \limsup_{l\to\infty}\left( h_{\n_{\lambda,t_{n_{k_l}}}}(\sigma)+t (\Psi_\lambda)_\ast(\n_{\lambda,t_{n_{k_l}}})\right)=\limsup_{l\to\infty} \PP_\lambda(t_{n_{k_l}})=\PP_\lambda(t).
		\end{align*}
		By Theorem \ref{relative-variational-principle} again, $\mu=\n_{\lambda,t}.$
	\end{proof}

    	\noindent{\bf Acknowledgements}. J. Cao was supported by the China Postdoctoral Science Foundation, No. 2025M783107. Y.-H. Qu was supported by the NSFC grant (12371090, 12571097).
	



\begin{thebibliography}{9999}
		
		\bibitem{AR1962} Abramov L. M., Rohlin V. A., {\it Entropy of a skew product of mappings with invariant measure.} (Russian) Vestnik Leningrad. Univ. 17 (1962), no. 7, 5-13.

        \bibitem{AG14}  Alpan G. and  Goncharov A.~P., {\em Two measures on Cantor sets}, J. Approx. Theory {\bf 186} (2014), 28-32.

         \bibitem{Azz20}  Azzam J., {\em Dimension drop for harmonic measure on Ahlfors regular boundaries},  Potential Anal.,53(3):1025-1041, 2020.
		
		\bibitem{Barreira2006}   Barreira L., {\it Nonadditive thermodynamic formalism: equilibrium and Gibbs measures. } Discrete Contin. Dyn. Syst. 16 (2006), no. 2, 279-305.

        \bibitem{Bat96}  Batakis A., {\em Harmonic measure of some Cantor type sets}, Ann. Acad. Sci. Fenn. Math. {\bf 21} (1996), no.~2, 255-270.

        \bibitem{BZ15}  Batakis A. and  Zdunik A., {\em Hausdorff and harmonic measures on non-homogeneous Cantor sets}, Ann. Acad. Sci. Fenn. Math.(2015), 40(1):279–303.
		
		\bibitem{BIST1989}  Bellissard J.,  Iochum B.,  Scoppola E. and  Testart D.,
		\emph{ Spectral properties of one dimensional quasi-crystals},
		Commun. Math. Phys. {\bf 125}(1989), 527-543.
		
		\bibitem{Billingsley1995} Billingsley P., {\em Probability and measure}. Third edition. Wiley Series in Probability and Mathematical Statistics. A Wiley-Interscience Publication. John Wiley \& Sons, Inc., New York, 1995.
		
		\bibitem{BC1992}   Bogensch\"utz, Thomas; Crauel, Hans {\em The Abramov-Rokhlin formula.} Ergodic theory and related topics, III (G\"ustrow, 1990), 32–35, Lecture Notes in Math., 1514, Springer, Berlin, 1992.

         \bibitem{Bou87}  Bourgain J., {\em On the Hausdorff dimension of harmonic measure in higher dimension}, Invent. Math. {\bf 87} (1987), no.~3, 477-483.
		
		\bibitem{Bowen2008}Bowen R., {\it Equilibrium states and the ergodic theory of Anosov diffeomorphisms.} Second revised edition. With a preface by David Ruelle. Edited by Jean-Ren\'e Chazottes. Lecture Notes in Mathematics, 470. Springer-Verlag, Berlin, 2008. 

        \bibitem{CJT26}  Cai Y.-Y.,  Jeznach C. and  Tolsa X., {\em A Circular Cantor Construction Without Dimension Drop for Harmonic Measure},  Preprint, arXiv:2610.15759, 2026.

        \bibitem{CJT2026}  Cai Y.-Y.,  Jeznach C. and  Tolsa X., {\em Failure of dimension drop for harmonic measure on Ahlfors
regular flat boundaries},  Preprint, arXiv:2610.15805, 2026.

       \bibitem{CY2026} Cao J. and Yu Z.-Y., \emph{The spectral characteristics of the Sturm Hamiltonian with eventually periodic type}, Ann. Henri Poincaré (2026) (online first).
		
		
		\bibitem{CQ2025} Cao J. and   Qu Y.-H., \emph{Almost sure dimensional properties for the spectrum and the density of states of Sturmian Hamiltonians}, 
		Adv. Math. 478 (2025), Paper No. 110387, 74 pp.

        \bibitem{Ca85} Carleson L. {\em On the support of harmonic measure for sets of Cantor type},  Ann. Acad. Sci. Fenn. Ser. A I Math. 10, 1985, 113-123.
		
		\bibitem{CM1992} Cawley R. and Mauldin D., {\em Multifractal decompositions of Moran fractals.} Adv. Math. 92 (1992), no. 2, 196-236.
		
		\bibitem{Da2007} Damanik D., {\em Strictly ergodic subshifts and associated operators.} Spectral theory and mathematical physics: a Festschrift in honor of Barry Simon's 60th birthday, 505-538, Proc. Sympos. Pure Math., 76, Part 2, Amer. Math. Soc., Providence, RI, 2007.
		
		\bibitem{Da2017}    Damanik D., {\em  Schr\"odinger operators with dynamically defined potentials}. Ergodic Theory Dynam. Systems 37 (2017), no. 6, 1681-1764.
		
		\bibitem{DEG2015} Damanik D., Embree M., Gorodetski A., {\em Spectral properties of Schr\"odinger operators arising in the study of quasicrystals}. Mathematics of aperiodic order, 307-370, Progr. Math., 309, Birkh\"auser/Springer, Basel, 2015.
		
		\bibitem{DG2012} Damanik D. and  Gorodetski A.,  \emph{ The density of states measure of the weakly coupled Fibonacci Hamiltonian}, Geom. Funct. Anal. 22 (2012), no. 4, 976-989.
		
		\bibitem{DGY2016} Damanik D., Gorodetski A., Yessen W., {\em The Fibonacci Hamiltonian}. Invent. Math. 206 (2016), no. 3, 629-692.

        \bibitem{DJJ23} David G.,  Jeznach C. and  Julia A. {\em Cantor sets with absolutely continuous harmonic measure.} J. Ec. polytech. Math., 10:1277-1298, 2023.
		
		\bibitem{EW2011} Einsiedler M.,  Ward T.,  {\em Ergodic theory with a view towards number theory.} Graduate Texts in Mathematics, 259. Springer-Verlag London, Ltd., London, 2011.
		
		\bibitem{Falconer1997}  Falconer K., {\em techniques in fractal geometry}, John Wiley\& Sons, 1997.
		
		\bibitem{FS2009}Feng D.-J., Shu L., {\em Multifractal analysis for disintegrations of Gibbs measures and conditional Birkhoff averages}. Ergodic Theory Dynam. Systems 29 (2009), no. 3, 885-918.
		
		\bibitem{FP1985} Frisch U. and Parisi G., {\em Fully developed turblence and intermittancy.} In  Turbulence and Predictability of Geophysical Flows and Climate Dynamics (eds Ghil M., Benzi R. and Parisi G.), North Holland,  (1985) 84-88.

        \bibitem{GM05} Garnett, J. and  Marshall D.,  {\em Harmonic measure},  New Math. Monogr. 2, Cambridge Univ. Press, Cambridge, 2005.

		
		\bibitem{Girand2014}  Girand A., \emph{Dynamical Green Functions and Discrete Schr\"odinger Operators with Potentials Generated by Primitive Invertible Substitution},
		Nonlinearity,  27 (2014) 527-543.
		
		\bibitem{HJKPS1986}  Halsey T. C., Jensen M. H., Kadanoff L. P., Procaccia I., and Shraiman B. I. {\em Fractal measures and their singularities: the characterization of strange sets.} Phys. Rev. A (3) 33 (1986), no. 2, 1141-1151. 
		
		\bibitem{IY2012} Iommi G., Yayama Y., {\em Almost-additive thermodynamic formalism for countable Markov shifts}. Nonlinearity 25 (2012), no. 1, 165-191.
		
		\bibitem{IK2002} Iosifescu M.,  Kraaikamp C., {\em Metrical theory of continued fractions.}
		Mathematics and its Applications, 547. Kluwer Academic Publishers, Dordrecht, 2002.
		
		\bibitem{Jagannathan2021}     Jagannathan A., {\em The Fibonacci quasicrystal: case study of hidden dimensions and multifractality.}  Rev. Modern Phys. 93 (2021), no. 4, 045001, 37 pp.

        \bibitem{JW88}  Jones P.~W. and  Wolff T.~H., {\em Hausdorff dimension of harmonic measures in the plane} , Acta Math. {\bf 161} (1988), no.~1-2, 131--144.
		
		\bibitem{Khinchin1936}Khinchin Y., {\em Zur metrischen Kettenbrucheorie}, Comp. Math.3(1936),276-285.
		
		\bibitem{Kifer1986} Kifer Y.,  {\it Ergodic theory of random transformations.} Progress in Probability and Statistics, 10. Birkh\"auser Boston, Inc., Boston, MA, 1986. 
		
		\bibitem{KKT1983} Kohmoto M.,  Kadanoff L. P.,  Tang C., {\it Localization problem in one dimension: mapping and escape}, {\em Phys. Rev. Lett.} {\bf 50} (1983), 1870-1872.
		
		\bibitem{KST1987}    Kohmoto M., Sutherland B. and  Tang C., {\em Critical wave functions and a Cantor-set spectrum of a one-dimensional quasicrystal model.} Phys. Rev. B (3) 35 (1987), no. 3, 1020-1033.
		
		\bibitem{Levy1936} L\'evy P., {\em Sur le development en fraction continue d'un nombre choisi au hazar}, Comp. Math3(1936),286-303.
		
		\bibitem{LQW2014}   Liu Q.-H.,   Qu Y.-H.,   Wen Z.-Y.,  \emph{ The fractal dimensions of the spectrum of Sturm Hamiltonian},  Adv. Math. 257 (2014), 285-336.
		
		\bibitem{Makarov1999} Makarov N. G., {\em Fine structure of harmonic measure.} Algebra i Analiz 10 (1998), no. 2, 1-62; reprinted in St. Petersburg Math. J. 10 (1999), no. 2, 217-268.

        \bibitem{MV86} Makarov, N. and  Volberg A., {\em On the harmonic measure of discontinuous fractals}, LOMI preprint E-6-86, Leningrad, 1986.
		
		\bibitem{Mei2014}  Mei M., \emph{  Spectra of Discrete Schr\"odinger Operators with Primitive Invertible Substitution Potentials}, J. Math. Phys. 55 (2014), no. 8, 082701, 22 pp.
		
		\bibitem{Mummert2006}    Mummert A., {\it The thermodynamic formalism for almost-additive sequences.} Discrete Contin. Dyn. Syst. 16 (2006), no. 2, 435-454.
		
		
		\bibitem{Munger2019}   Munger P., {\em Frequency dependence of H\"older continuity for quasiperiodic Schr\"odinger operators}. J. Fractal Geom. 6 (2019), no. 1, 53-65.
		
		
		\bibitem{Olsen1995}    Olsen L. {\it A multifractal formalism.}  Adv. Math. 116 (1995), no. 1, 82–196.
		
		\bibitem{Olsen2000}  Olsen L. {\it Multifractal geometry.} Fractal geometry and stochastics, II (Greifswald/Koserow, 1998), 3–37, Progr. Probab., 46, Birkh\"auser, Basel, 2000.
		
		\bibitem{OPRSS1983}  Ostlund S.,  Pandit R.,  Rand D.,  Schellnhuber H., Siggia E., \emph{ One-dimensional Schr\"odinger equation with an almost periodic potential}, {  Phys. Rev. Lett.} 50 (1983), 1873-1877.
		
		\bibitem{Parthasarathy1967} Parthasarathy K. R., {\it Probability measures on metric spaces.} Probability and Mathematical Statistics, No. 3. Academic Press, Inc., New York-London, 1967.
		
		\bibitem{Pesin1997}     Pesin Y., {\it Dimension theory in dynamical systems. Contemporary views and applications. } Chicago Lectures in Mathematics. University of Chicago Press, Chicago, IL, 1997. 
		
		\bibitem{PW1997}     Pesin Y. and Weiss H., {\it The multifractal analysis of Gibbs measures: motivation, mathematical foundation, and examples.} Chaos 7 (1997), no. 1, 89-106.
		
		\bibitem{Qu2016} Qu Y.-H., {\em The spectral properties of the strongly coupled Sturm Hamiltonian of eventually constant type}. Ann. Henri Poincar\'e 17 (2016), no. 9, 2475-2511.
		
		\bibitem{Qu2018}Qu Y.-H., {\em Exact-dimensional property of density of states measure of Sturm Hamiltonian}. Int. Math. Res. Not. IMRN 2018, no. 17, 5417-5454.
		
		\bibitem{Rand1989}    Rand D. A., {\em The singularity spectrum $f(\alpha)$ for cookie-cutters.} Ergodic Theory Dynam. Systems 9 (1989), no. 3, 527-541. 
		
		\bibitem{Ransford1995}     Ransford T. {\em Potential theory in the complex plane.} London Mathematical Society Student Texts, 28. Cambridge University Press, Cambridge, 1995. 
		
		\bibitem{Rokhlin1952} Rokhlin V. A., {\em On the fundamental ideas of measure theory}. Amer. Math. Soc. Translation 1952, (1952). 1-52.
		
		\bibitem{RP1998} R\"udinger A. and Pi\'echon F., {\em On the multifractal spectrum of the Fibonacci chain}, J. Phys. A: Math. Gen. 31 (1998), 155-164.
		
		\bibitem{Sarig2009}Sarig O.,  {\em Lecture Notes on Thermodynamic Formalism for Topological Markov shifts}, Penn. State Uni., available 2009.
		
		\bibitem{Simon2007}    Simon B. {\it Equilibrium measures and capacities in spectral theory.} Inverse Probl. Imaging 1 (2007), no. 4, 713-772.
		
		\bibitem{VO2016} Viana M.,  Oliveira K., {\it Foundations of ergodic theory.} Cambridge Studies in Advanced Mathematics, 151. Cambridge University Press, Cambridge, 2016.

        \bibitem{Vo93} Volberg A., {\em On the dimension of harmonic measure of Cantor repellers},  The Michigan Mathematical Journal, 40 (1993), 239–258.
		
		\bibitem{Zorich2004}  Zorich V. A.  {\em Mathematical analysis. I.} Translated from the 2002 fourth Russian edition by Roger Cooke. Universitext. Springer-Verlag, Berlin, 2004.

	\end{thebibliography}
\end{document}